\documentclass[12pt,reqno]{amsart}
\usepackage{amsmath,amssymb,amsthm,mathrsfs,mathtools}
\usepackage[left=1.4in,right=1.4in,top=1.2in,bottom=1.2in]{geometry}
\usepackage{enumitem}
\setlist[enumerate]{itemsep=0.5ex}
\usepackage{cite}
\usepackage{microtype}
\usepackage{needspace}
\usepackage{tikz}
\usepackage{placeins}
\usetikzlibrary{decorations.pathreplacing}
\usepackage[hidelinks]{hyperref}
\usepackage{bookmark}
\hypersetup{pdftitle={Decay rate and the Baum-Connes conjecture for high rank cocompact lattices},
 pdfauthor={Qiaochu Ma, Shivam Tiwari, Guoliang Yu},
 pdfsubject={Convolution estimates and the reduced assembly map for uniform lattices},
 pdfkeywords={decay rate, cocompact lattices, CAT(0) spaces, Baum-Connes conjecture}}
\theoremstyle{plain}
\newtheorem{theorem}{Theorem}[section]
\newtheorem{proposition}[theorem]{Proposition}
\newtheorem{lemma}[theorem]{Lemma}
\newtheorem{corollary}[theorem]{Corollary}
\theoremstyle{definition}
\newtheorem{definition}[theorem]{Definition}
\theoremstyle{remark}
\newtheorem{remark}[theorem]{Remark}

\numberwithin{equation}{section}
\newcommand{\R}{\mathbb R}
\newcommand{\C}{\mathbb C}
\newcommand{\Cr}{C_r^*}
\providecommand{\colonequals}{\coloneqq}
\DeclareMathOperator{\supp}{supp}

\title[Decay rate and the Baum--Connes conjecture]{Decay rate and the Baum--Connes conjecture for high rank cocompact lattices}
\author{Qiaochu Ma}
\address[Qiaochu Ma]{Department of Mathematics, Texas A\&M University }
\email{qiaochu@tamu.edu}

\author{Shivam Tiwari}
\address[Shivam Tiwari]{Department of Mathematics, Texas A\&M University }
\email{shivamt@tamu.edu}

\author{Guoliang Yu}
\address[Guoliang Yu]{Department of Mathematics, Texas A\&M University }
\email{guoliangyu@tamu.edu}
\date{}
\begin{document}
\begin{abstract}
We prove the Baum--Connes conjecture for cocompact lattices in Lie groups with finitely many connected components whose identity component is reductive. More generally, we prove the conjecture for cocompact lattices in finite products whose factors are such Lie groups or algebraic groups over nonarchimedean local fields whose algebraic identity component is reductive. Over finite extensions of $\mathbb Q_p$, we also allow algebraic factors whose connected affine part is reductive. In particular, these products may include factors  $\mathrm{SL}_n(\mathbb R)$, $\mathrm{GL}_n(\mathbb R)$, $\mathrm{SL}_n(\mathbb Q_p)$ and $\mathrm{GL}_n(\mathbb Q_p)$ for every prime $p$. These results also hold for finite extensions of the lattices. We also prove the conjecture for discrete groups acting properly and cocompactly by isometries on proper $\operatorname{CAT}(0)$ spaces of finite asymptotic Assouad--Nagata dimension. To prove these results, we first show that each of these discrete groups has decay rate zero. This means that, for functions $f$ supported in a word ball of radius $R$ in $\Gamma$, the operator norm of convolution by $f$ on $\ell^2(\Gamma)$ is bounded by $e^{o(R)}\|f\|_2$, uniformly over all such functions. We then prove that, for any finitely generated group $\Gamma$ whose decay rate vanishes along a sequence of radii that go to infinity, the inclusion of the maximal unconditional completion of the group algebra $\mathbb C[\Gamma]$ into the reduced group $C^*$-algebra $C_r^*(\Gamma)$ induces an isomorphism on $K$-theory. We combine this comparison theorem with our decay rate vanishing theorem and Lafforgue's theorem to obtain the Baum--Connes conjecture for cocompact lattices. We also characterize decay rate vanishing for cocompact lattices in arbitrary Lie groups with finitely many connected components: it holds precisely when the universal covering group of the identity component is a product of a semisimple group and a group of polynomial growth. Finally, we prove the Baum--Connes conjecture whenever the noncompact semisimple part commutes with the solvable radical, including examples with positive lower decay rate.
\end{abstract}

\maketitle
\markboth{Q. Ma, S. Tiwari, and G. Yu}{Decay rate and the Baum--Connes conjecture}

\begingroup\small\tableofcontents\endgroup

\section{Introduction}\label{s1}

One can use the Baum--Connes conjecture to compute the $K$-theory of the reduced group $C^*$-algebra and the higher indices of elliptic operators~\cite{MR996437,MR1292018,MR1907596}. For a countable discrete group $\Gamma$, let $\underline E\Gamma$ denote the universal space for proper $\Gamma$-actions. The Baum--Connes conjecture for $\Gamma$ is that the reduced assembly map
\begin{equation}\label{1.1}
  \mu_r^\Gamma\colon K_j^\Gamma(\underline E\Gamma) \longrightarrow K_j(C_r^*(\Gamma))
\end{equation}
is an isomorphism for $j=0,1$. Here $K_j^\Gamma(\underline E\Gamma)$ is equivariant $K$-homology with $\Gamma$-compact supports, defined as the direct limit of $K_j^\Gamma(Y)$ over invariant subcomplexes $Y\subseteq\underline E\Gamma$ with compact quotient. If a closed manifold has fundamental group $\Gamma$, the lift of an elliptic operator to its universal cover defines an equivariant $K$-homology class. The image of this class under the assembly map~\eqref{1.1} is the higher index of the operator.

The purpose of this article is to prove the Baum--Connes conjecture for cocompact lattices in Lie groups with finitely many connected components whose identity component is reductive. More generally, we prove the conjecture for cocompact lattices in finite products whose factors are such Lie groups or algebraic groups over nonarchimedean local fields whose algebraic identity component is reductive. Over finite extensions of $\mathbb Q_p$, we also allow algebraic factors whose connected affine part is reductive. Here the connected affine part is the largest connected affine normal subgroup of the identity component; see Corollary \ref{c6.8}. In particular, these products may include factors  $\mathrm{SL}_n(\mathbb R)$, $\mathrm{GL}_n(\mathbb R)$, $\mathrm{SL}_n(\mathbb Q_p)$ and $\mathrm{GL}_n(\mathbb Q_p)$ for every prime $p$. We also prove the conjecture for finite extensions of these lattices. We also prove the conjecture for discrete groups acting properly and cocompactly by isometries on proper $\operatorname{CAT}(0)$ spaces of finite asymptotic Assouad--Nagata dimension.

Our key new idea in the proof is to use the group decay rate to study the Baum--Connes conjecture. We prove that the decay rate vanishes for the cocompact lattices in Theorem \ref{t6.1} and Corollary \ref{c6.8}. By Theorem \ref{t1.6}, when the decay rate vanishes, the inclusion of the maximal unconditional completion of the group algebra into the reduced group $C^*$-algebra induces an isomorphism on $K$-theory. We combine this $K$-theory isomorphism with Lafforgue's theorem (Theorem \ref{t5.1}) to obtain the Baum--Connes conjecture for cocompact lattices.

\subsection{Cocompact lattices and the assembly map}\label{s1.1}

A \emph{lattice} in a locally compact group $G$ is a discrete subgroup $\Gamma<G$ such that $G/\Gamma$ admits a finite, nonzero, $G$-invariant Borel measure. We also express this condition by saying that $\Gamma$ has finite covolume in $G$. A lattice is \emph{cocompact}, also called a \emph{uniform lattice}, if $G/\Gamma$ is compact.

\begin{theorem}[Baum--Connes conjecture for cocompact lattices]\label{t1.1}
Let $G$ be a Lie group with finitely many connected components whose identity component is reductive. Let $\Gamma<G$ be a cocompact lattice. For every discrete group $\Lambda$ containing $\Gamma$ as a subgroup of finite index, the reduced assembly map
\begin{equation}
  \mu_r^\Lambda\colon K_j^\Lambda(\underline E\Lambda) \longrightarrow K_j(C_r^*(\Lambda))
\end{equation}
is an isomorphism.
\end{theorem}

In particular, by Theorem \ref{t1.1}, the Baum--Connes conjecture holds for cocompact lattices in $\mathrm{SL}_n(\R)$ and $\mathrm{SL}_n(\C)$,  as well as in $\mathrm{GL}_n(\R)$ and $\mathrm{GL}_n(\C)$. Lafforgue previously proved the case of cocompact lattices in $\mathrm{SL}_3(\R)$ and $\mathrm{SL}_3(\C)$ \cite{MR1652538,MR1957086}.

The \emph{radical} of a finite dimensional real Lie algebra is its largest solvable ideal. Here solvable means that repeatedly taking brackets eventually gives the zero algebra. We call a Lie algebra \emph{semisimple} if its radical is zero, and \emph{reductive} if its radical is its center. Equivalently, a reductive Lie algebra is a direct sum of an abelian Lie algebra and a semisimple Lie algebra. We call a connected Lie group semisimple or reductive when its Lie algebra has the corresponding property. Thus every connected semisimple Lie group is reductive, and we impose no linearity assumption or finiteness condition on its center.
The linear reductive groups form another familiar class of examples. We call a connected Lie group \emph{linear reductive} here if it has a faithful realization as a closed subgroup $G_1\subseteq\mathrm{GL}_N(\R)$ stable under transpose. Let $K=G_1\cap\mathrm O(N)$, which is a maximal compact subgroup of $G_1$. The homogeneous space $G_1/K$ is a complete simply connected Riemannian symmetric space of nonpositive sectional curvature, possibly with a Euclidean factor~\cite{MR1920389}. For $\mathrm{GL}_n(\R)$ and $\mathrm{GL}_n(\C)$, the maximal compact subgroups are respectively $\mathrm O(n)$ and $\mathrm U(n)$.

We briefly explain how we use decay rate vanishing (Theorem \ref{t1.3}), the $K$-theory comparison (Theorem \ref{t1.6}), and Lafforgue's theorem (Theorem \ref{t5.1}) to prove Theorem \ref{t1.1}. For $f$ in the group algebra $\C[\Gamma]$ of finitely supported functions on $\Gamma$, let $\lambda(f)$ be left convolution on $\ell^2(\Gamma)$, and let $|f|(g)=|f(g)|$. Lafforgue introduced the \emph{maximal unconditional completion} $A_\Gamma$ of $\C[\Gamma]$ in the norm
\begin{equation}
  \|f\|_{A_\Gamma}=\|\lambda(|f|)\|.
\end{equation}
It is maximal in the sense that every unconditional completion that embeds naturally and continuously in $C_r^*(\Gamma)$ also embeds continuously in $A_\Gamma$~\cite{MR1914617,MR2273463}. By~\cite[Proposition~1.7.6]{MR1914617}, we can factor the reduced assembly map~\eqref{1.1} as
\begin{equation}\label{1.4}
  K_j^\Gamma(\underline E\Gamma) \xrightarrow{\ \mu_{A_\Gamma}^\Gamma\ } K_j(A_\Gamma) \xrightarrow{\ \iota_*\ } K_j(C_r^*(\Gamma)),
\end{equation}
where $\iota$ is the natural inclusion.

Lafforgue proved that $\mu_{A_\Gamma}^\Gamma$ in~\eqref{1.4} is an isomorphism when $\Gamma$ acts properly by isometries on a complete, simply connected Riemannian manifold with sectional curvature in $[-b,0]$ for some $b\geqslant0$ and with bounded covariant derivative of the curvature tensor \cite[Theorem~0.0.2]{MR1914617}. In \S\,\ref{s5}, we prove that if the decay rate vanishes, then $\iota_*$ in~\eqref{1.4} is an isomorphism (Theorem \ref{t1.6}).
A cocompact lattice in a connected semisimple Lie group with finite center acts properly and cocompactly on a symmetric space, which satisfies the curvature conditions in Theorem \ref{t5.1}. In \S\,\ref{s2}, \S\,\ref{s3}, and \S\,\ref{s4}, we prove that the decay rates vanish for the cocompact lattice under consideration. By Theorem \ref{t1.6} and Theorem \ref{t5.1}, both maps in~\eqref{1.4} are isomorphisms. This proves the Baum--Connes conjecture for such lattices. We prove the remaining cases of Theorem \ref{t1.1} using the reductions in \S\,\ref{s6}.

We emphasize here that, for a general finitely generated group $\Gamma$, the subalgebra $A_\Gamma$ need not be closed under holomorphic functional calculus in $C_r^*(\Gamma)$ (see \S\,\ref{s1.3} for an example). Connes introduced dense holomorphically closed subalgebras of a $C^*$-algebra as noncommutative smooth structures \cite{MR1303779}. If a dense subalgebra is closed under holomorphic functional calculus, then its inclusion into the ambient $C^*$-algebra induces an isomorphism on $K$-theory. Using a noncommutative Oka principle, Bost proved $K$-theory isomorphisms for certain dense subalgebras even when they are not closed under holomorphic functional calculus \cite[\S\,1.3.1 and Theorem~2.2.1]{MR1062964}. In Theorem \ref{t1.6}, we likewise do not assume that $A_\Gamma$ is closed under holomorphic functional calculus.

For groups with rapid decay, one can construct such a completion using Sobolev norms \cite{MR1303779,MR1066176,MR943303,MR1010979,MR972078,MR1907596}. When $\Gamma$ has rapid decay with respect to a word length $w$, the corresponding Sobolev completion $H_w^s(\Gamma)$ is, for sufficiently large $s$, an unconditional Banach algebra closed under holomorphic functional calculus in $C_r^*(\Gamma)$~\cite{MR1303779,MR1066176,MR1957086}. Valette conjectured rapid decay for cocompact isometric actions on symmetric spaces and affine buildings~\cite[Conjecture~7]{MR1907596}. Lafforgue proved the rapid decay property for cocompact lattices in $\mathrm{SL}_3(\R)$ and $\mathrm{SL}_3(\C)$~\cite{MR1774859}. Chatterji and Ruane proved rapid decay for lattices in simple real-rank-one Lie groups with finite center~\cite{MR2153902}. 
A crucial difference in our approach is that we only require the vanishing of lower rate in Theorem \ref{t1.6}, a more flexible condition than the rapid decay property.

\subsection{The decay function and the decay rate}\label{s1.2}

We now define the decay rate and state our decay estimate for cocompact lattices. The decay rate of a group compares the operator norm of convolution by a finitely supported function on the group with its $\ell^2$-norm. We will also give a similar result  for $\operatorname{CAT}(0)$ groups.

Let $\Gamma$ be finitely generated, with finite symmetric generating set $S$ and word length $w$. A \emph{length} on $\Gamma$ is a function $L:\Gamma\to[0,\infty)$ satisfying $L(e)=0$, $L(g^{-1})=L(g)$, and $L(gh)\leqslant L(g)+L(h)$. We consider proper lengths, meaning that the ball $B_L(R)=\{g\in\Gamma \mid L(g)\leqslant R\}$ is finite for every $R$. For a proper isometric action on a proper metric space, the orbit length $\ell(g)=d(o,go)$ is another example; it may vanish at nonidentity elements fixing $o$.

For $f\in\C[\Gamma]$, left convolution on $\ell^2(\Gamma)$ is given by
\begin{equation}
  (\lambda(f)\xi)(x)=\sum_{g\in\Gamma}f(g)\xi(g^{-1}x).
\end{equation}
We write $\|f\|_2=(\sum_g|f(g)|^2)^{1/2}$ and let $\|\lambda(f)\|$ be the operator norm. The norm closure of $\lambda(\C[\Gamma])$ is $C_r^*(\Gamma)$.

\begin{definition}\label{d1.2}
Let $C_L(R)$ be the smallest constant satisfying $\|\lambda(f)\|\leqslant C_L(R)\|f\|_2$ for every $f\in\C[\Gamma]$ supported in the ball $B_L(R)$. Equivalently,
\begin{equation}\label{1.6}
  C_L(R)=\sup_{\substack{0\ne f\in\C[\Gamma]\\ \supp f\subseteq B_L(R)}} \frac{\|\lambda(f)\|}{\|f\|_2}.
\end{equation}
Following Ma and Yu~\cite[(1.12)]{MY}, define the \emph{decay function} and \emph{upper decay rate} by
\begin{equation}\label{1.7}
  \Psi_{\Gamma,L}(R)=\log C_L(R),\qquad \psi_{\Gamma,L}=\limsup_{R\to\infty} \frac{\Psi_{\Gamma,L}(R)}R.
\end{equation}
The \emph{lower decay rate} is $\underline\psi_{\Gamma,L}= \liminf_{R\to\infty}\Psi_{\Gamma,L}(R)/R$. We use \emph{decay rate} to denote the upper decay rate.
\end{definition}

For $f$ supported in $B_L(R)$, by the triangle inequality and the Cauchy--Schwarz inequality we have
\begin{equation}\label{1.8}
  \|\lambda(f)\|\leqslant\|f\|_1\leqslant|B_L(R)|^{1/2}\|f\|_2, \qquad 1\leqslant C_L(R)\leqslant|B_L(R)|^{1/2}.
\end{equation}
Thus $C_L(R)$ is nondecreasing, and the upper decay rate is at most half the exponential growth rate of the balls. For an amenable group with a word length, we have equality in the upper bound for $C_L(R)$ from~\eqref{1.8}. See~\eqref{7.41}.

Zero decay rate means that $\log C_L(R)=o(R)$, or equivalently, for every $\varepsilon>0$ there is $D_\varepsilon<\infty$ such that
\begin{equation}\label{1.9}
  \|\lambda(f)\|\leqslant D_\varepsilon e^{\varepsilon R}\|f\|_2 \qquad(\supp f\subseteq B_L(R)).
\end{equation}
The lower decay rate is zero if and only if $\log C_L(R_j)/R_j\to0$ along some $R_j\to\infty$. Ma and Yu called the condition in~\eqref{1.9} the \emph{subexponential decay property} in work on simplicial volume~\cite[(1.19)]{MY}; see also \cite{KPT}. For rapid decay, we require the stronger polynomial bound $C_w(R)\leqslant D(1+R)^s$. We observe that a change of finite generating set does not affect the vanishing of either decay rate.


\begin{theorem}[Decay for cocompact lattices]\label{t1.3}
Let $G$ be a Lie group with finitely many connected components whose identity component is reductive. Let $\Gamma<G$ be a cocompact lattice. For every word length $w$ on $\Gamma$, there are constants $C>0$ and $R_0>e$ such that
\begin{equation}\label{1.10}
  0\leqslant\log C_w(R)\leqslant C R\sqrt{\frac{\log\log R}{\log R}} \qquad(R\geqslant R_0).
\end{equation}
In particular, both the upper and lower decay rates vanish. The same conclusions hold for every finite extension of $\Gamma$. When $G$ is connected, the estimate also holds for the orbit length $\ell(g)=d(o,go)$ on $G/K$, where $K$ is maximal compact, $o\in G/K$ is any basepoint, and $d$ comes from any $G$-invariant Riemannian metric.
\end{theorem}

The constants may depend on the lattice, generating set, and, for orbit length, the metric and basepoint. In contrast, a cocompact lattice in the solvable Lie group $\mathrm{Sol}$ has strictly positive lower decay rate (Remark \ref{r7.8}). Thus the conclusion of Theorem \ref{t1.3} does not extend to arbitrary Lie groups. In \S\,\ref{s7}, we characterize exactly when a cocompact lattice in a Lie group with finitely many connected components has decay rate zero. This happens precisely when the universal covering group of the identity component is a product of a semisimple group and a group of polynomial growth (Theorem \ref{t7.1}). We also prove the Baum--Connes conjecture when the noncompact semisimple part commutes with the solvable radical, even when the radical has exponential growth (Theorem \ref{t7.5}). This larger class includes nonamenable lattices with positive lower decay rate.

\subsection{Decay rates and the maximal unconditional completion}\label{s1.3}

We prove the Baum--Connes conjecture for discrete groups acting properly and cocompactly by isometries on proper $\operatorname{CAT}(0)$ spaces of finite asymptotic Assouad--Nagata dimension. In particular, by Corollary \ref{c1.5}, the conjecture holds for lattices in $\mathrm{SL}_n(\mathbb Q_p)$ and $\mathrm{GL}_n(\mathbb Q_p)$, for every prime $p$. Lafforgue proved the case of lattices in $\mathrm{SL}_3(\mathbb Q_p)$ \cite{MR1914617}, using the rapid decay theorem of Ramagge, Robertson, and Steger \cite{MR1633983}.

We first prove decay rate vanishing by establishing~\eqref{1.12}. We then apply Theorem \ref{t1.6} to compare the $K$-theory of the maximal unconditional completion with that of the reduced group $C^*$-algebra. Finally, we apply Lafforgue's theorem on unconditional completions~\cite[Theorem~0.0.2]{MR1914617} to obtain our results on the Baum--Connes conjecture.

Recall that a metric space $(X,d)$ is \emph{geodesic} if, for any $x,y\in X$, there is a map $\gamma:[0,d(x,y)]\to X$ with $\gamma(0)=x$, $\gamma(d(x,y))=y$, and
\begin{equation}
  d(\gamma(s),\gamma(t))=|s-t| \qquad\text{for all }s,t\in[0,d(x,y)].
\end{equation}
We call the image of such a map a \emph{geodesic segment} joining $x$ to $y$.

A \emph{$\operatorname{CAT}(0)$ space} is a geodesic metric space in which distances between points on the sides of a geodesic triangle are no greater than the corresponding distances in a Euclidean triangle with the same side lengths. Every pair of points in such a space determines a unique geodesic segment and hence a unique midpoint. We call a metric space \emph{proper} if every closed bounded subset is compact.  A complete, simply connected Riemannian manifold of nonpositive sectional curvature is a classical example of a proper $\operatorname{CAT}(0)$ space.

We say that a metric space has \emph{finite asymptotic Assouad--Nagata dimension} if there are constants $N\in\mathbb N$, $\kappa>0$, and $t_0>0$ such that, for every $t\geqslant t_0$, we can cover it by $N$ families of subsets with the following properties: every set in the cover has diameter at most $\kappa t$, and distinct sets in the same family have distance at least $t$. We use the same constants $N$ and $\kappa$ at every sufficiently large scale. We use this linear bound on diameters to localize convolution operators of propagation $R$ to sets of diameter at most a fixed multiple of $R$.

\begin{theorem}[Groups acting on $\operatorname{CAT}(0)$ spaces]\label{t1.4}
Let a finitely generated group $\Gamma$ act properly and cocompactly by isometries on a proper $\operatorname{CAT}(0)$ space $X$ of finite asymptotic Assouad--Nagata dimension. We fix a word length $w$ and an orbit length $\ell(g)=d(o,go)$ for $o\in X$.
\begin{enumerate}[label=\textup{(\roman*)}]
\item\label{t1.4(i)} For each $L\in\{w,\ell\}$, there are constants $C>0$ and $R_0>e$ such that
\begin{equation}\label{1.12}
  0\leqslant\log C_L(R)\leqslant C R\sqrt{\frac{\log\log R}{\log R}} \qquad(R\geqslant R_0).
\end{equation}
In particular, the group $\Gamma$ has vanishing upper and lower decay rates: $\underline\psi_{\Gamma,L}=\psi_{\Gamma,L}=0$.
\item\label{t1.4(ii)} The reduced assembly map $\mu_r^\Gamma$ in~\eqref{1.1} is an isomorphism.
\end{enumerate}
\end{theorem}

We will complete the proof for part~\ref{t1.4(i)} of Theorem \ref{t1.4} in \S\,\ref{s2}, \S\,\ref{s3}, and \S\,\ref{s4}, and part~\ref{t1.4(ii)} of Theorem \ref{t1.4} in \S\,\ref{s5}.

For a prime $p$, let $\mathbb Q_p$ denote the field of $p$-adic numbers, the completion of $\mathbb Q$ with respect to the $p$-adic absolute value
\begin{equation}\label{1.13}
  |x|_p=p^{-v_p(x)}\qquad(x\neq0),\qquad |0|_p=0,
\end{equation}
where $v_p(x)$ is the exponent of $p$ in the prime factorization of the nonzero rational number $x$. Applying Theorem \ref{t1.4} to Bruhat--Tits buildings, we obtain the following corollary for lattices over $p$-adic fields.

\begin{corollary}\label{c1.5}
Let $p$ be a prime, let $n\geqslant2$, and let $\Gamma$ be a lattice in either $\mathrm{SL}_n(\mathbb Q_p)$ or $\mathrm{GL}_n(\mathbb Q_p)$. Then $\Gamma$ is finitely generated, and for every word length $w$ on $\Gamma$, there are constants $C>0$ and $R_0>e$ such that
\begin{equation}\label{1.14}
  0\leqslant \log C_w(R) \leqslant CR\sqrt{\frac{\log\log R}{\log R}} \qquad(R\geqslant R_0).
\end{equation}
In particular, the upper and lower decay rates vanish, and the reduced assembly map
\begin{equation}
  \mu_r^\Gamma\colon K_*^\Gamma(\underline E\Gamma) \longrightarrow K_*(C_r^*(\Gamma))
\end{equation}
is an isomorphism.
\end{corollary}

Every lattice in $\mathrm{SL}_n(\mathbb Q_p)$ or $\mathrm{GL}_n(\mathbb Q_p)$ is cocompact \cite[Example~5.C.10(1)]{MR3561300}. To apply Theorem \ref{t1.4}, we use the Bruhat--Tits building $B$ of $\mathrm{PGL}_n(\mathbb Q_p)$ for $\mathrm{SL}_n(\mathbb Q_p)$, and the enlarged building $B\times\mathbb R$ for $\mathrm{GL}_n(\mathbb Q_p)$. An element $g\in\mathrm{GL}_n(\mathbb Q_p)$ acts on the real factor by translation through $v_p(\det g)$, where $\det$ is the determinant and we use the valuation $v_p$ in~\eqref{1.13}.

Both spaces are proper $\operatorname{CAT}(0)$ spaces of finite asymptotic Assouad--Nagata dimension \cite[Theorems~2.6 and~3.3]{MR2200122}. The lattice $\Gamma$ acts properly and cocompactly by isometries on the corresponding space. By Theorem \ref{t1.4}, we obtain~\eqref{1.14} and the Baum--Connes conjecture for $\Gamma$. We explain this application and establish the more general product results in \S\,\ref{s6}.

\begin{theorem}\label{t1.6}
Let $\Gamma$ be a finitely generated group with zero lower decay rate. Let $A_\Gamma$ be the completion of $\C[\Gamma]$ in the norm $\|f\|_{\mathrm{abs}}=\|\lambda(|f|)\|$, where $|f|(g)=|f(g)|$. The inclusion $\iota\colon A_\Gamma\hookrightarrow\Cr(\Gamma)$ induces an isomorphism on complex topological $K$-theory.
\end{theorem}


Unlike the rapid decay case, even when the decay rate is zero, the subalgebra $A_\Gamma$ need not be closed under holomorphic functional calculus in $C_r^*(\Gamma)$. To see this, we choose a countable locally finite group $H$ and a self-adjoint element $h\in\ell^1(H)$ whose spectrum in $\ell^1(H)$ contains a nonreal number $z$~\cite[Example~2.10]{MR4031113} (recall a  group is called locally finite if  every finitely generated subgroup is finite). The element $h$ necessarily has infinite support, since every finitely supported self-adjoint element belongs to the group algebra of a finite subgroup and hence has real spectrum. By~\cite[Theorem~A]{MR3267517}, $H$ embeds in a finitely generated group $\Gamma$ of subexponential growth. In particular, $\Gamma$ is amenable. For every $f\in\mathbb C[\Gamma]$ with nonnegative coefficients, by amenability we have $\|\lambda(f)\|=\|f\|_1.$ Indeed, the inequality $\|\lambda(f)\|\leqslant\|f\|_1$ always holds, while the reverse inequality follows by testing convolution on normalized characteristic functions of large F{\o}lner sets. Consequently, for an arbitrary $f\in\mathbb C[\Gamma]$, we have $ \|f\|_{A_\Gamma} =\|\lambda(|f|)\| =\||f|\|_1 =\|f\|_1.$ Thus $A_\Gamma=\ell^1(\Gamma)$ isometrically. Moreover, since $\Gamma$ has subexponential growth, its upper decay rate is zero by~\eqref{1.8}. Now $h$ is self-adjoint in $C_r^*(\Gamma)$, so its spectrum in this $C^*$-algebra is real. Since $z$ is nonreal, the function $ F(\lambda)=\frac{1}{z-\lambda} $ is holomorphic on a neighborhood of the spectrum, and $F(h)=(z1-h)^{-1}$ belongs to $C_r^*(\Gamma)$. However, by the choice of $z$, $F(h)$ does not belong to $A_\Gamma$. Hence $A_\Gamma$ is not closed under holomorphic functional calculus in $C_r^*(\Gamma)$.

This example is consistent with Theorem \ref{t1.6}. In~\eqref{5.10} we prove equality of spectra for matrices over $\mathbb C[\Gamma]$. For the $K$-theory isomorphism, we do not need equality of spectra for arbitrary elements of $A_\Gamma$.

For the groups in Theorem \ref{t1.4}, $\iota_*$ is an isomorphism by Theorem \ref{t1.6}, and $\mu_{A_\Gamma}^\Gamma$ is an isomorphism by Theorem \ref{t5.1}. By the factorization
\begin{equation}
  \mu_r^\Gamma=\iota_*\circ\mu_{A_\Gamma}^\Gamma
\end{equation}
we conclude that the reduced assembly map is an isomorphism. In \S\,\ref{s6}, for cocompact lattices in Lie groups with finitely many connected components, reductive identity component, and infinite center, we construct an amenable normal subgroup $N$ such that the quotient $\Gamma/N$ acts properly on a symmetric space of nonpositive curvature. We show that the number of elements of $N$ in a word ball grows at most polynomially. Using this polynomial bound, we apply Proposition \ref{p6.3} to transfer the decay estimate from $\Gamma/N$ to $\Gamma$. We then apply Lemma \ref{l6.4} to prove the Baum--Connes conjecture. Here we use Lafforgue's theorem with coefficients~\cite[Theorem~0.0.2]{MR1914617}.

\medskip
\noindent\textit{History and perspective.} We recall some results on the Baum--Connes conjecture. Pimsner and Voiculescu proved the conjecture for free groups ~\cite{MR670181,MR860685}. Kasparov used $KK$-theory to prove split injectivity of the reduced assembly map for closed discrete subgroups of Lie groups with finitely many connected components~\cite{MR918241}. Higson and Kasparov proved the conjecture with coefficients for groups admitting proper affine isometric actions on Hilbert space~\cite{MR1821144}. Julg and Kasparov proved the Baum-Connes conjecture for discrete subgroups of $SU(n,1)$ ~\cite{MR1332908}. Lafforgue developed Banach $KK$-theory and proved that the assembly map for unconditional completions is an isomorphism for groups acting properly on suitable nonpositively curved manifolds or properly and cocompactly on proper $\operatorname{CAT}(0)$ spaces~\cite{MR1914617,MR1957086}. For the proof of the conjecture for hyperbolic groups and their subgroups by this method, see \cite{MR1914617,MR1914618}; Lafforgue later proved the conjecture with coefficients for hyperbolic groups~\cite{MR2874956}. Matthey, Oyono-Oyono, and Pitsch proved the Baum-Connes conjecture for fundamental groups of all 3-dimensional manifolds ~\cite{MR2415334,MR1869625}.

If the reduced assembly map~\eqref{1.1} is injective, then the strong Novikov conjecture holds for $\Gamma$~\cite[\S\,7]{MR1292018}. Injectivity is now known for many groups including  hyperbolic groups~\cite{MR1066176,MR1204787}, groups of finite asymptotic dimension~\cite{MR1626745}, groups coarsely embeddable into Hilbert space~\cite{MR1728880}~\cite{MR1779613}~\cite{MR1905840}, and countable linear groups \cite{MR2217050}. Kasparov and Skandalis proved it for weakly bolic groups ~\cite{MR1998480}. Connes used cyclic cohomology to prove the Novikov conjecture for Gelfand-Fuchs classes \cite{MR866491}. The conjecture was later proved for discrete subgroups of diffeomorphism groups ~\cite{MR4268302,GWXY}, and for groups admitting suitable coarse embeddings into Banach spaces \cite{MR2980001,TianYu}.

For arbitrary groups, the reduced assembly map~\eqref{1.1} need not be injective or surjective. In particular,  OpenAI constructed a finitely generated torsion-free group with an infinite order class in $K_0(B\Gamma)$ whose  higher index vanishes \cite{OAIInj}, and a projection of irrational canonical trace outside the image of the rationalized assembly map~\cite{OAISurj}. Using the construction in~\cite{OAISurj}, one can realize every $r\in(0,1)$ as the trace of a projection in the reduced group $C^*$-algebra $C_r^*(G_r)$ of some finitely generated group $G_r$~\cite{YuTrace}. For irrational $r$, the obstruction to surjectivity follows from L\"uck's trace theorem~\cite[Theorem~0.3]{MR1914619}.

For maximal group $C^*$-algebras, Cuntz proved that the maximal assembly map is an isomorphism for free groups ~\cite{MR679696}. Higson and Kasparov proved that the maximal assembly map is an isomorphism for groups admitting proper affine isometric actions on Hilbert space~\cite[Theorem~1.1]{MR1821144}. Connes discovered that Kazhdan's property T is an obstruction to surjectivity of the maximal assembly map in the early 1980's ~\cite{MR1303779}. Yet the injectivity of the maximal assembly map is still open.

Despite these counterexamples, the Baum--Connes conjecture remains open in general for discrete subgroups of Lie groups with finitely many connected components. Recent results on scalar curvature confirm important geometric results predicted by the Baum-Connes conjecture. Ma, Wang, Xie, Yu, and Zhu proved that the simplicial volume of a closed oriented manifold with spin universal cover vanishes under nonnegative scalar curvature \cite[Corollary~1.2]{PSCVol}. More recently, they proved that all higher $\widehat A$-genera of such a manifold vanish under positive scalar curvature \cite[Theorem~1.1]{PSCHigherA}, as predicted by the Baum--Connes and Gromov--Lawson--Rosenberg conjectures.

\medskip
\noindent\textit{Organization of the article.} In \S\,\ref{s2}, we show an operator norm localization principle: compressing a convolution operator to a word ball preserves a fixed fraction of its norm. We also estimate the norm of the matrix associated with path segments having a fixed label. In \S\,\ref{s3}, we repeatedly pair consecutive points and take their midpoints to assign group labels to segments of closed paths and control how these labels change along a path. In \S\,\ref{s4}, we count the possible label sequences and complete the proof of the decay estimate in Theorem \ref{t1.4}. In \S\,\ref{s5}, we prove the $K$-theory comparison theorem for the inclusion $A_\Gamma\hookrightarrow C_r^*(\Gamma)$. We combine Theorem \ref{t1.6} with~\eqref{1.12} and Theorem \ref{t5.1} to prove the Baum--Connes conjecture for groups acting properly and cocompactly by isometries on proper $\operatorname{CAT}(0)$ spaces of finite asymptotic Assouad--Nagata dimension. In Proposition \ref{p5.2}, we also prove the conjecture for certain extensions with amenable kernel. In \S\,\ref{s6}, we prove the decay rate estimates and the Baum--Connes conjecture for cocompact lattices in Lie groups with finitely many connected components and reductive identity component, in algebraic groups over nonarchimedean local fields with reductive algebraic identity component, and in finite products of these groups. We also prove these results for finite extensions of the lattices. In Corollary \ref{c6.8}, we extend Theorem \ref{t6.1} to algebraic factors over finite extensions of $\mathbb Q_p$ whose connected affine part is reductive. In \S\,\ref{s7}, we characterize decay rate vanishing for cocompact lattices in arbitrary Lie groups with finitely many connected components. We then prove the Baum--Connes conjecture when the noncompact semisimple part commutes with the solvable radical.

\section{Localizing and estimating convolution operator norms}
\label{s2}

In this section, we begin the proof of the decay rate
estimate in part~\ref{t1.4(i)} of Theorem~\ref{t1.4}:
if a finitely generated group $\Gamma$ acts properly
and cocompactly by isometries on a proper
$\operatorname{CAT}(0)$ space of finite asymptotic
Assouad--Nagata dimension, then $\Gamma$ has decay
rate zero.

We first prove a norm localization principle for
convolution operators in the sense of~\cite{MR2419930}.
For a function $f$ supported in a word ball of radius
$R$, we show that the compression of the convolution
operator $\lambda(f)$ to a larger word ball of radius
proportional to $R$ preserves a fixed fraction of its
operator norm. Writing $U$ for this compression, we
use the fact that the trace of $(U^*U)^m$ bounds
$\|U\|^{2m}$ from above. It thus suffices to estimate
traces of powers of finite positive matrices.

We then express these traces as sums over closed paths,
with each path weighted by a product of matrix entries
of $U^*U$. Here a path is a finite sequence
$x_0,\ldots,x_m$ of group elements in the larger word
ball, and it is closed if $x_m=x_0$.
Consecutive elements need not be connected by a generator.

The key idea in estimating these sums is to divide
each closed path into segments and assign a group
element, called a label, to each segment.
For a fixed label, we form a matrix whose entries
sum the weights of segments with that label and
prescribed endpoints.
We show that, with a suitable labeling rule and the
normalization $\|f\|_2=1$, fixing a label improves the
operator norm bound for this matrix from
$\|\lambda(f)\|^{2s}$ to $\|\lambda(f)\|^{2s-1}$,
where $s$ is the number of steps in a segment.
This improvement accumulates as we divide a closed
path into more segments.

To benefit from this improved estimate, we also need
to bound the number of possible label sequences.
In \S\,\ref{s3}, we use the $\operatorname{CAT}(0)$
geometry of $X$ to construct labels for which such
a bound is possible. In \S\,\ref{s4}, we combine
the norm estimate for segments with fixed labels
and the bound on the number of label sequences to
complete the proof of the decay rate estimate.

We fix a finite symmetric generating set $S$ of $\Gamma$, and let $w(g)$ denote the corresponding word length. Suppose that $\Gamma$ acts properly and cocompactly by isometries on a proper geodesic metric space $X$. We choose a basepoint $o\in X$, and write
\begin{equation}\label{2.1}
  \ell(g)\colonequals d(o,go)
\end{equation}
for the orbit length of $g$. By cocompactness, there is a constant $b_0\geqslant0$ such that every point of $X$ lies within distance $b_0$ of $\Gamma o$. For each $p\in X$, we choose $r(p)\in\Gamma$ satisfying $d(p,r(p)o)\leqslant b_0$. By our assumptions,  there are constants $a\geqslant1$ and $b\geqslant0$ such that
\begin{equation}\label{2.2}
  \ell(g)\leqslant a\,w(g),\qquad w(g)\leqslant a\,\ell(g)+b \qquad(g\in\Gamma).
\end{equation}

In Lemma \ref{l2.1}, we show that the norm of the compression to a suitable ball is at least a fixed fraction of the norm of the convolution operator. This is an instance of the operator norm localization property introduced by Chen, Tessera, Wang, and Yu~\cite[Definitions~2.2 and~2.3]{MR2419930}.

\begin{lemma}\label{l2.1}
Let $\Gamma$ be a finitely generated group acting properly and cocompactly by isometries on a proper geodesic metric space $X$ of finite asymptotic Assouad--Nagata dimension. We fix a word length $w$ on $\Gamma$.

Then there are constants $D\geqslant1$ and $c>0$ such that, for every $R\geqslant1$ and every $f\in\mathbb C[\Gamma]$ supported in $B_w(R)$, the compression of $T\colonequals \lambda(f)$ to $W\colonequals B_w(DR)$ satisfies
\begin{equation}\label{2.3}
  \|P_WTP_W\|\geqslant c\|T\|.
\end{equation}
Here $P_W$ denotes the orthogonal projection from $\ell^2(\Gamma)$ onto $\ell^2(W)$.
\end{lemma}

\begin{proof}
We use the right-invariant metric $d_r(x,y)\colonequals w(yx^{-1})$ on $\Gamma$. We write $T(y,x)$ for the entry in row $y$ and column $x$ of the matrix of $T$ in the standard basis of $\ell^2(\Gamma)$. Since $T(y,x)=f(yx^{-1})$, this entry vanishes whenever $d_r(x,y)>R$. Thus $T$ has propagation at most $R$ in this metric.

We first partition $\Gamma$ into sets and arrange them in $q$ families, where $q$ is independent of $R$, such that every set has diameter at most $D_0R$ and distinct sets in the same family are separated by distance greater than $3R$. Here $D_0$ is also independent of $R$.

To obtain this partition, use the finite asymptotic Assouad--Nagata dimension of $X$. For every sufficiently large $t$, there is a cover of $X$ by a fixed number $q$ of families, with each set of diameter at most $\kappa t$ and distinct sets in the same family separated by distance at least $t$, where $\kappa$ is fixed.

Take $t\colonequals 3aR+t_0$, with $t_0$ sufficiently large, and pull the cover back to $\Gamma$ by $x\mapsto x^{-1}o$.

If $C$ and $C'$ are distinct sets in the same family, then for every $x\in C$ and $y\in C'$,
\begin{equation}\label{2.4}
  d_r(x,y)=w(yx^{-1}) \geqslant \frac{1}{a}d(x^{-1}o,y^{-1}o) \geqslant \frac{t}{a}>3R.
\end{equation}
Thus their $R$-neighborhoods are disjoint. By~\eqref{2.2}, each set also has diameter at most $a\kappa t+b\leqslant D_0R$ for a suitable constant $D_0$. To obtain the required partition, we assign each point to one of the sets containing it and discard empty sets.

Let
\begin{equation}\label{2.5}
  u\colonequals \sup_C\|TP_C\|,
\end{equation}
where $C$ runs through the sets of the partition and $P_C$ denotes the orthogonal projection onto $\ell^2(C)$. For $\xi\in\ell^2(\Gamma)$, let $\xi_\alpha$ denote its restriction to the union of the sets in the $\alpha$-th family. Since $T$ has propagation at most $R$, the vector $TP_C\xi$ is supported in the $R$-neighborhood of $C$. These neighborhoods are disjoint for distinct sets in the same family. Consequently, we have
\begin{equation}\label{2.6}
  \|T\xi_\alpha\|_2^2 \leqslant u^2\|\xi_\alpha\|_2^2.
\end{equation}
Summing over the $q$ families and applying the Cauchy--Schwarz inequality, we obtain
\begin{equation}\label{2.7}
  \begin{split}
    \|T\xi\|_2 &\leqslant\sum_{\alpha=1}^q\|T\xi_\alpha\|_2\\
    &\leqslant u\sum_{\alpha=1}^q\|\xi_\alpha\|_2\\
    &\leqslant\sqrt q\,u\|\xi\|_2.
  \end{split}
\end{equation}

Suppose that $T\ne0$. By~\eqref{2.5} and~\eqref{2.7}, we can choose a set $C$ in the partition such that
\begin{equation}\label{2.8}
  \|TP_C\|\geqslant\frac{\|T\|}{2\sqrt q}.
\end{equation}
We choose $x_*\in C$. Right translation by $x_*^{-1}$ preserves $d_r$ and commutes with $T$. It maps $C$ and its $R$-neighborhood into the ball $B_w((D_0+1)R)$. Hence the norm of the compression of $T$ to this ball is at least the norm of the restriction of $T$ to $\ell^2(C)$.

We take $D\colonequals D_0+1$ and $c\colonequals 1/(2\sqrt q)$ to complete the proof of Lemma \ref{l2.1}. The case $T=0$ is immediate.
\end{proof}

We now use Lemma \ref{l2.1} to estimate the convolution norm. It is enough to consider functions $f$ with nonnegative coefficients, since
\begin{equation}\label{2.9}
  |\lambda(f)\xi|\leqslant\lambda(|f|)|\xi|
\end{equation}
pointwise, and $\||f|\|_2=\|f\|_2$. We may also normalize $\|f\|_2=1$.

We fix such a function supported in $B_w(R)$, and let
\begin{equation}\label{2.10}
  T\colonequals \lambda(f).
\end{equation}
We choose $W\colonequals B_w(DR)$ as in Lemma \ref{l2.1}, and define
\begin{equation}\label{2.11}
  U\colonequals \left.P_WTP_W\right|_{\ell^2(W)},\qquad A\colonequals U^*U.
\end{equation}
Since $T\delta_e=f$, where $\delta_e$ is the unit vector supported at the identity,
\begin{equation}\label{2.12}
  \|T\|\geqslant\|T\delta_e\|_2=1.
\end{equation}
By Lemma \ref{l2.1}, we have $\|U\|\geqslant c\|T\|$.

The matrix $A$ is positive semidefinite. It also has nonnegative entries, since the entries of $U$ are nonnegative. Let
\begin{equation}\label{2.13}
  a_f\colonequals f^*\ast f,\qquad f^*(g)\colonequals f(g^{-1}),
\end{equation}
where the formula for $f^*$ in~\eqref{2.13} holds because $f$ is real. For $x,y\in W$ we have
\begin{equation}\label{2.14}
  \begin{split}
    A(y,x) &=\sum_{u\in W}f(uy^{-1})f(ux^{-1})\\
    &\leqslant (T^*T)(y,x) =a_f(yx^{-1}).
  \end{split}
\end{equation}

For each integer $m\geqslant1$, we expand the trace of $A^m$ as
\begin{equation}\label{2.15}
  \operatorname{Tr}(A^m) = \sum_{x_0,\ldots,x_{m-1}\in W} \prod_{i=0}^{m-1}A(x_{i+1},x_i), \qquad x_m=x_0.
\end{equation}
Thus every closed path $x_0,x_1,\ldots,x_m=x_0$ in $W$ has an associated nonnegative weight
\begin{equation}\label{2.16}
  \prod_{i=0}^{m-1}A(x_{i+1},x_i),
\end{equation}
and $\operatorname{Tr}(A^m)$ is the sum of these weights over all closed paths of $m$ steps.

On the other hand, the largest eigenvalue of $A$ is $\|U\|^2$, so
\begin{equation}\label{2.17}
  \operatorname{Tr}(A^m)\geqslant\|U\|^{2m}\geqslant(c\|T\|)^{2m}.
\end{equation}
By~\eqref{2.15} and~\eqref{2.17}, the total weight of the closed paths is at least $(c\|T\|)^{2m}$. We next prove an upper bound for the sum in~\eqref{2.15}.

We divide each closed path into shorter segments and assign a group element to each segment. We shall estimate the norm of the matrix obtained by summing only over segments with a fixed label.

For a segment $x_0,\ldots,x_s$ of $s$ steps, suppose that a rule assigns a group element $\Phi(x_0,\ldots,x_s)\in\Gamma$. For a fixed $z\in\Gamma$, we consider the matrix $K_z$ whose $(y,x)$ entry is the sum of the weights of all such segments from $x$ to $y$ with label $z$. We prove~\eqref{2.21} for every discrete group $\Gamma$.

\begin{lemma}\label{l2.2}
Let $\Gamma$ be a discrete group, let $W\subset\Gamma$ be finite, and let $f\in\mathbb C[\Gamma]$ have nonnegative coefficients and satisfy $\|f\|_2=1$. Let
\begin{equation}\label{2.18}
  T\colonequals \lambda(f),\qquad U\colonequals \left.P_WTP_W\right|_{\ell^2(W)},\qquad A\colonequals U^*U.
\end{equation}
Let $s\geqslant1$, and suppose that $\Phi\colon\Gamma^{s+1}\to\Gamma$ satisfies
\begin{equation}\label{2.19}
  \Phi(x_0h,\ldots,x_sh) =h^{-1}\Phi(x_0,\ldots,x_s) \qquad(h\in\Gamma).
\end{equation}
For $z\in\Gamma$ and $x,y\in W$, define
\begin{equation}\label{2.20}
  K_z(y,x)\colonequals \sum_{\substack{x_0,\ldots,x_s\in W\\ x_0=x,\,x_s=y\\ \Phi(x_0,\ldots,x_s)=z}} \prod_{i=1}^s A(x_i,x_{i-1}).
\end{equation}
Then the matrix $K_z$ satisfies
\begin{equation}\label{2.21}
  \|K_z\|\leqslant\|a_f^{*s}\|_2\leqslant \|T\|^{2s-1},
\end{equation}
where $a_f\colonequals f^*\ast f$ and $a_f^{*s}$ denotes its $s$-fold convolution power.
\end{lemma}

\begin{proof}
For a segment $x_0,\ldots,x_s$, define
\begin{equation}\label{2.22}
  g_i\colonequals x_ix_{i-1}^{-1},\qquad 1\leqslant i\leqslant s.
\end{equation}
We call $g_i$ the \emph{increment} from $x_{i-1}$ to $x_i$, since $x_i=g_ix_{i-1}$. We let
\begin{equation}\label{2.23}
  u_0\colonequals e,\qquad u_i\colonequals g_i\cdots g_1\quad(1\leqslant i\leqslant s).
\end{equation}
Then $x_i=u_ix_0$. By~\eqref{2.19}, if the segment has label $z$, we have
\begin{equation}\label{2.24}
  z=x_0^{-1}\Phi(u_0,\ldots,u_s),
\end{equation}
and hence
\begin{equation}\label{2.25}
  x_0=\Phi(u_0,\ldots,u_s)z^{-1}.
\end{equation}
Given $z$ and the successive increments $g_1,\ldots,g_s$, we recover the starting point $x_0$ from~\eqref{2.25} and then all the other vertices from $x_i=u_ix_0$.

To estimate $K_z$, we fix $g\in\Gamma$ and consider the entries $K_z(gx,x)$. Each list of increments satisfying $g_s\cdots g_1=g$ contributes at most once when we sum over the possible starting points. By~\eqref{2.14},
\begin{equation}\label{2.26}
  \sum_{\substack{x\in W\\gx\in W}}K_z(gx,x) \leqslant \sum_{g_s\cdots g_1=g} \prod_{i=1}^s a_f(g_i) =a_f^{*s}(g).
\end{equation}

Since the entries of $K_z$ are nonnegative, for each $g$ the sum of the squares of the entries $K_z(gx,x)$ is at most the square of their sum. Summing over $g$ and using~\eqref{2.26}, we obtain
\begin{equation}\label{2.27}
  \|K_z\|^2 \leqslant\|K_z\|_{\mathrm{HS}}^2 =\sum_{g\in\Gamma} \sum_{\substack{x\in W\\gx\in W}}K_z(gx,x)^2 \leqslant\sum_{g\in\Gamma}a_f^{*s}(g)^2 =\|a_f^{*s}\|_2^2,
\end{equation}
where $\|\cdot\|_{\mathrm{HS}}$ denotes the Hilbert--Schmidt norm.

Finally, since $a_f=f^*\ast f$, we have
\begin{equation}\label{2.28}
  \begin{split}
    \|a_f^{*s}\|_2 &=\|(T^*T)^{s-1}T^*(T\delta_e)\|_2\\
    &\leqslant \|T\|^{2s-1}\|f\|_2 =\|T\|^{2s-1}.
  \end{split}
\end{equation}
This completes the proof.
\end{proof}

To see the improvement in~\eqref{2.21}, we first sum the weights of all segments of $s$ steps without fixing the label. We obtain the matrix $A^s$, whose norm satisfies
\begin{equation}\label{2.29}
  \|A^s\|\leqslant \|T\|^{2s}.
\end{equation}
For a fixed label $z$, we obtain from Lemma \ref{l2.2} the stronger bound
\begin{equation}\label{2.30}
  \|K_z\|\leqslant \|T\|^{2s-1}.
\end{equation}
Comparing~\eqref{2.29} and~\eqref{2.30}, we see that the exponent of $\|T\|$ decreases by one when we fix the label $z$.

If we divide a closed path of $m=ks$ steps into $k$ consecutive segments, we can fix labels $z_0,\ldots,z_{k-1}$ for the segments and use~\eqref{2.21} to obtain a bound of $\|T\|^{2m-k}$ for the norm of the product $K_{z_{k-1}}\cdots K_{z_0}$.

To obtain an upper bound for $\operatorname{Tr}(A^m)$, we also need to count the possible label sequences. In \S\,\ref{s3}, we use repeated midpoint averaging to construct labels that depend only on the vertices of their respective segments. In \S\,\ref{s4}, we count these label sequences and combine this count with the norm estimate~\eqref{2.21} in Lemma \ref{l2.2} to obtain the required convolution norm estimate.

\section{Midpoint averaging and geometric labeling of paths}\label{s3}

In this section, we use the geometry of a $\operatorname{CAT}(0)$
space to shorten closed paths by repeated
midpoint averaging. In Lemma \ref{l3.1}, we
obtain a closed path with small average edge length
relative to the radius of the ball containing the
original path. We then use the vertices of the
shorter path to assign group labels to segments of
the original path. In \S\,\ref{s4}, we use the bound~\eqref{4.7} on the total
distance between successive label orbit points
to estimate the number of possible label
sequences.

The key geometric property is the strong convexity
of the squared distance function in a
$\operatorname{CAT}(0)$ space. If $u$ is the midpoint
of two points $p$ and $q$, then for any basepoint $o$,
\begin{equation}\label{3.1}
 d(o,u)^2
 \leqslant \frac{1}{2}d(o,p)^2+\frac{1}{2}d(o,q)^2
 -\frac{1}{4}d(p,q)^2.
\end{equation}
Applying this inequality to all consecutive pairs
of vertices of a closed path, we see that each
midpoint iteration decreases the sum of the squared
distances of the vertices from $o$ by at least one
quarter of the sum of the squared edge lengths.
Since squared distances are nonnegative, the initial
sum of squared distances from $o$ bounds the
cumulative decrease over all iterations.
In Lemma~\ref{l3.1}, we use this observation to
choose a suitable number of midpoint iterations
and obtain a quantitative bound on the sum of
the squared edge lengths of the resulting closed path.

Starting with the orbit points of a closed path, we pair consecutive points and take their midpoints. We repeat this procedure with the midpoints. After $j$ iterations, each point depends only on $2^j$ consecutive original orbit points. Using~\eqref{3.1}, we show that we can choose $j$ so that the closed path through the points at level $j$ has small average edge length relative to the radius of the ball containing the original orbit points.

We then use the vertices of this shorter path to assign group labels to the corresponding segments of the original path. Each label depends only on the vertices of its segment, as in~\eqref{3.17} and~\eqref{3.18}.

We now assume that $X$ is a $\operatorname{CAT}(0)$ space. We write $\operatorname{mid}(p,q)$ for the midpoint of the unique geodesic joining $p$ and $q$. For each integer $j\geqslant0$ and each ordered sequence of $2^j$ points $p_0,\ldots,p_{2^j-1}$ in $X$, we define its \emph{dyadic midpoint} $\beta_j(p_0,\ldots,p_{2^j-1})$ recursively as follows. Set
\begin{equation}\label{3.2}
  \beta_0(p_0)\colonequals p_0
\end{equation}
and
\begin{equation}\label{3.3}
  \beta_{j+1}(p_0,\ldots,p_{2^{j+1}-1}) \colonequals\operatorname{mid}\bigl( \beta_j(p_0,\ldots,p_{2^j-1}), \beta_j(p_{2^j},\ldots,p_{2^{j+1}-1}) \bigr).
\end{equation}
In other words, we divide the sequence into two halves, take the dyadic midpoint of each half, and then take the midpoint of these two dyadic midpoints. Thus we successively take midpoints of neighboring pairs until only one point remains. Since midpoints commute with isometries, $\beta_j$ also commutes with isometries.

Recall from Lemma \ref{l2.1} that $R\geqslant1$ is the radius of the word ball containing the support of $f$, and $D\geqslant1$ is a constant independent of $R$ and $f$ such that the operator norm of $\lambda(f)$ is localized to the word ball $W=B_w(DR)$. Let $x_0,\ldots,x_m=x_0$ be a closed path in $W$, where $m=2^L$ and $L\geqslant1$, and let $p_i\colonequals x_i^{-1}o$ for $0\leqslant i<m$, here $o$ is the base point chosen in \S\,\ref{s2}. By~\eqref{2.2},
\begin{equation}\label{3.4}
  d(o,p_i)=\ell(x_i^{-1}) \leqslant aw(x_i^{-1})\leqslant aDR.
\end{equation}
Let $B\colonequals aD$. Since closed balls in a $\operatorname{CAT}(0)$ space are convex, all the points obtained by midpoint averaging remain in the closed ball of radius $BR$ centered at $o$.

We call the points obtained after $l$ rounds of pairing the points at level $l$. Thus
\begin{equation}\label{3.5}
  q_i^l\colonequals \beta_l(p_{i2^l},\ldots,p_{(i+1)2^l-1}), \qquad 0\leqslant l\leqslant L,\quad 0\leqslant i<2^{L-l}.
\end{equation}
In particular, $q_i^0=p_i$ and $q_i^{l+1}=\operatorname{mid}(q_{2i}^l,q_{2i+1}^l)$. In Lemma \ref{l3.1}, we estimate the weighted sum of the squared distances between paired points and the length of the closed path.

\begin{lemma}\label{l3.1}
We assume that $d(o,p_i)\leqslant BR$ for every $i$, and let
\begin{equation}\label{3.6}
  \delta_i^l\colonequals d(q_{2i}^l,q_{2i+1}^l), \qquad 0\leqslant l<L,\quad 0\leqslant i<2^{L-l-1}.
\end{equation}
Then
\begin{equation}\label{3.7}
  \sum_{l=0}^{L-1}2^{l-1}\sum_i(\delta_i^l)^2 \leqslant B^2mR^2.
\end{equation}
For every integer $1\leqslant J\leqslant L$, there is $j\in\{1,\ldots,J\}$ such that, with $k_j=m/2^j$,
\begin{equation}\label{3.8}
  \sum_{i=0}^{k_j-1}d(q_i^j,q_{i+1}^j) \leqslant\frac{8BRk_j}{\sqrt J}, \qquad q_{k_j}^j=q_0^j.
\end{equation}
\end{lemma}

\begin{proof}
We let $u=\operatorname{mid}(p,q)$, and choose a Euclidean comparison triangle with vertices $\bar o,\bar p,\bar q$. Let $\bar u=(\bar p+\bar q)/2$. By the $\operatorname{CAT}(0)$ inequality and the Euclidean formula for the length of a median, we have
\begin{equation}\label{3.9}
  d(o,u)^2 \leqslant|\bar o-\bar u|^2 =\tfrac12d(o,p)^2+\tfrac12d(o,q)^2 -\tfrac14d(p,q)^2.
\end{equation}
Each point at level $l$ represents $2^l$ original vertices. We use the weighted sum
\begin{equation}\label{3.10}
  V_l\colonequals2^l\sum_i d(o,q_i^l)^2.
\end{equation}
Apply~\eqref{3.9} to each pair $q_{2i}^l,q_{2i+1}^l$, multiply by $2^{l+1}$, and sum over $i$. We obtain
\begin{equation}\label{3.11}
  V_{l+1}\leqslant V_l-2^{l-1}\sum_i(\delta_i^l)^2.
\end{equation}
Since $V_0\leqslant B^2mR^2$ and $V_L\geqslant0$, we obtain~\eqref{3.7} by summing~\eqref{3.11} over $l=0,\ldots,L-1$.

We fix a level $1\leqslant j\leqslant L$, and let $k_j\colonequals m/2^j$. We next relate the length of the closed path at level $j$ to the distances between paired points at levels $l\geqslant j$. The midpoint operations above level $j$ form a finite binary tree. We use a separate vertex for each occurrence of $q_i^l$, even when two of these points coincide in $X$. For $j\leqslant l<L$, join $q_i^{l+1}$ to $q_{2i}^l$ and $q_{2i+1}^l$. Each of these two edges has length $\delta_i^l/2$, so the total edge length is $\sum_{l=j}^{L-1}\sum_i\delta_i^l$. We count the edges separately even if their geodesic segments in $X$ overlap.

We traverse this tree starting at its root. At each vertex $q_i^{l+1}$, we follow the branch through $q_{2i}^l$ before the branch through $q_{2i+1}^l$, returning along each edge. In this way, we obtain a closed walk that traverses every edge twice and visits the leaves in the order $q_0^j,\ldots,q_{k_j-1}^j$. Starting the closed walk at $q_0^j$ and applying the triangle inequality, we obtain
\begin{equation}\label{3.12}
  \sum_{i=0}^{k_j-1}d(q_i^j,q_{i+1}^j) \leqslant2\sum_{l=j}^{L-1}\sum_i\delta_i^l,
\end{equation}
where $q_{k_j}^j=q_0^j$. Thus, to bound the length of the closed path through the points at level $j$, it suffices to find a level $j$ for which the total edge length of the tree above that level is small relative to $BRk_j$.

To choose a level, we let
\begin{equation}\label{3.13}
  e_l\colonequals\frac{2^{l-1}\sum_i(\delta_i^l)^2}{B^2mR^2} \quad(0\leqslant l<L), \qquad e_l\colonequals0\quad(l\geqslant L).
\end{equation}
By~\eqref{3.7}, we have $\sum_{l\geqslant0}e_l\leqslant1$. At level $l$ there are $m/2^{l+1}$ pairs, so by the Cauchy--Schwarz inequality we have
\begin{equation}\label{3.14}
  \sum_i\delta_i^l \leqslant \left(\frac{m}{2^{l+1}}\right)^{1/2} \left(\sum_i(\delta_i^l)^2\right)^{1/2} =\frac{mBR}{2^l}\sqrt{e_l}.
\end{equation}
At level $j$, there are $m/2^j$ blocks. We divide the total edge length above level $j$ by $BR$ times this number and then sum over $j=1,\ldots,J$. Using~\eqref{3.14}, the geometric series, and the Cauchy--Schwarz inequality, we obtain
\begin{equation}\label{3.15}
  \begin{split}
    \sum_{j=1}^J\frac{2^j}{mBR} \sum_{l=j}^{L-1}\sum_i\delta_i^l &\leqslant \sum_{j=1}^J\sum_{l\geqslant j}2^{-(l-j)}\sqrt{e_l}\\
    &\leqslant 2\sum_{l=1}^J\sqrt{e_l} +2\sum_{l>J}2^{-(l-J)}\sqrt{e_l}\\
    &\leqslant2\sqrt J+2\leqslant4\sqrt J.
  \end{split}
\end{equation}
In the last line of~\eqref{3.15}, we used $\sum_l e_l\leqslant1$ and $\sqrt{e_l}\leqslant1$. The left-hand side of~\eqref{3.15} is a sum of $J$ nonnegative terms. For at least one $j\leqslant J$, we have
\begin{equation}\label{3.16}
  \sum_{l=j}^{L-1}\sum_i\delta_i^l \leqslant\frac{4BRk_j}{\sqrt J}.
\end{equation}
Combining~\eqref{3.12} and~\eqref{3.16} we obtain ~\eqref{3.8}.
\end{proof}

Each $q_i^j$ depends only on the $2^j$ orbit points in its block. We now use $q_i^j$ to assign a group label to the corresponding segment of the original path. For a segment of $2^j$ steps, we use its first $2^j$ vertices in the midpoint construction; its last vertex starts the next block. We use the map $r\colon X\to\Gamma$ chosen in \S\,\ref{s2}, which satisfies $d(p,r(p)o)\leqslant b_0$ for every $p\in X$. We choose the labels so that multiplying every vertex on the right by $h$ multiplies the label on the left by $h^{-1}$, as required in~\eqref{2.19}.

\begin{lemma}\label{l3.2}
For an integer $j\geqslant0$, we let $s=2^j$. For a segment $y_0,\ldots,y_s$ in $\Gamma$, we write
\begin{equation}\label{3.17}
  \beta\colonequals\beta_j(y_0^{-1}o,\ldots,y_{s-1}^{-1}o)
\end{equation}
and define its label by
\begin{equation}\label{3.18}
  \Phi_j(y_0,\ldots,y_s)\colonequals y_0^{-1}r(y_0\beta).
\end{equation}
Then
\begin{equation}\label{3.19}
  d\bigl(\Phi_j(y_0,\ldots,y_s)o,\beta\bigr)\leqslant b_0,
\end{equation}
and $\Phi_j$ satisfies~\eqref{2.19}. In particular, the label depends only on the vertices of the segment.
\end{lemma}

\begin{proof}
By the definition of $r$ and the isometric action,
\begin{equation}\label{3.20}
  \begin{split}
    d\bigl(\Phi_j(y_0,\ldots,y_s)o,\beta\bigr) &=d\bigl(r(y_0\beta)o,y_0\beta\bigr)\\
    &\leqslant b_0.
  \end{split}
\end{equation}
It remains to verify equivariance. Let $h\in\Gamma$ and multiply every group element in the segment on the right by $h$. The corresponding orbit points change by
\begin{equation}\label{3.21}
  y_t^{-1}o\longmapsto(y_th)^{-1}o=h^{-1}y_t^{-1}o.
\end{equation}
Midpoints commute with isometries, so $\beta$ changes to $h^{-1}\beta$. The first group element changes from $y_0$ to $y_0h$. Consequently, the label of the translated segment is
\begin{equation}\label{3.22}
  (y_0h)^{-1}r\bigl((y_0h)(h^{-1}\beta)\bigr) =h^{-1}y_0^{-1}r(y_0\beta) =h^{-1}\Phi_j(y_0,\ldots,y_s).
\end{equation}
Thus~\eqref{3.22} is precisely~\eqref{2.19}. The construction works for every segment of $s$ steps in $\Gamma$, including when the group action has nontrivial stabilizers.
\end{proof}

\section{Proof of the decay rate vanishing theorem}
\label{s4}

In this section, we complete the proof of
part~\ref{t1.4(i)} of Theorem~\ref{t1.4}:
when $\Gamma$ acts properly and cocompactly by
isometries on a proper $\operatorname{CAT}(0)$ space
$X$ of finite asymptotic Assouad--Nagata dimension,
its decay rate is zero.
We also prove the quantitative estimate~\eqref{1.12}.

Our strategy is to combine the improved operator norm
estimate obtained by fixing labels with a bound on
the number of possible label sequences.
Recall from \S\,\ref{s2} that $\operatorname{Tr}(A^m)$
is the sum of the weights of all closed paths of
$m$ steps in~\eqref{2.15}.
When $\|f\|_2=1$, dividing a closed path into $k$
segments and prescribing their labels improves
the operator norm bound from $\|\lambda(f)\|^{2m}$
to $\|\lambda(f)\|^{2m-k}$ by~\eqref{2.21}.

The geometric construction in \S\,\ref{s3} allows
us to bound the number of possible label sequences
by estimating the total distance between successive
label orbit points.
We sum the improved norm estimates over all possible
label sequences to obtain an upper bound for
$\operatorname{Tr}(A^m)$.
Comparing this upper bound with the lower bound
in~\eqref{2.17} gives the desired estimate for $C_w(R)$.
The comparison~\eqref{2.2} between word length and
orbit length then gives the corresponding estimate
for $C_\ell(R)$.

We now fix integers $1\leqslant J<L$, let $m\colonequals2^L$, and consider a closed path $x_0,\ldots,x_m=x_0$ in $W=B_w(DR)$, here the constants $D$ and $R$ as in Lemma \ref{l2.1}. For each $1\leqslant j\leqslant J$, we let
\begin{equation}\label{4.1}
  s_j\colonequals2^j,\qquad k_j\colonequals m/s_j.
\end{equation}
We divide the path into $k_j$ consecutive segments of $s_j$ steps. We let $q_i^j$ be the point obtained by taking dyadic midpoints of the orbit points
\begin{equation}\label{4.2}
  x_{is_j}^{-1}o,\ldots,x_{(i+1)s_j-1}^{-1}o, \qquad 0\leqslant i<k_j,
\end{equation}
here $o$ is the base point chosen in \S\,\ref{s2}. We let
\begin{equation}\label{4.3}
  z_i\colonequals\Phi_j(x_{is_j},\ldots,x_{(i+1)s_j})
\end{equation}
be the label from Lemma \ref{l3.2}. We call $j$ a \emph{good level} for this path if
\begin{equation}\label{4.4}
  \sum_{i=0}^{k_j-1}d(q_i^j,q_{i+1}^j) \leqslant \frac{8BRk_j}{\sqrt J}, \qquad q_{k_j}^j=q_0^j.
\end{equation}
By~\eqref{3.8} in Lemma \ref{l3.1}, every closed path has at least one good level $j\leqslant J$.

We let $\mathcal D_{j,m}$ be the set of all label sequences $(z_0,\ldots,z_{k_j-1})$ arising from paths for which $j$ is good. We estimate their number by first counting the possible values of $z_0$ and then bounding the word lengths of the successive increments $z_i^{-1}z_{i+1}$.

\begin{lemma}\label{l4.1}
There are constants $C_1,C_2>0$, depending only on $a,b,b_0,B$ and the finite generating set, such that
\begin{equation}\label{4.5}
  |\mathcal D_{j,m}| \leqslant \exp\left(C_1R+ C_2k_j\left(\frac{R}{\sqrt J}+1\right)\right).
\end{equation}
In particular, these constants do not depend on $R,J,L,j$ or the path.
\end{lemma}

\begin{proof}
We first estimate the number of possible values of $z_0$. All the original orbit points lie in $B(o,BR)$. Since this ball is convex, their dyadic midpoints remain in the same ball. Thus $d(o,q_0^j)\leqslant BR$. By~\eqref{3.19}, we have $d(z_0o,q_0^j)\leqslant b_0$. Applying~\eqref{2.2}, we obtain
\begin{equation}\label{4.6}
  w(z_0)\leqslant a(BR+b_0)+b.
\end{equation}
Since the generating set $S$ is finite, there are at most $\exp(C_1R)$ possible values of $z_0$, after choosing a suitable constant $C_1$.

We next estimate how far the successive labels can move. By~\eqref{3.19} in Lemma \ref{l3.2}, for every $i$ we have $d(z_io,q_i^j)\leqslant b_0$. Applying the triangle inequality and using~\eqref{4.4}, we obtain
\begin{equation}\label{4.7}
  \sum_{i=0}^{k_j-2}d(z_io,z_{i+1}o) \leqslant k_j\left(\frac{8BR}{\sqrt J}+2b_0\right).
\end{equation}
The sum in~\eqref{4.4} also includes the distance from the last point back to the first; we do not need that distance in this count.

We call the group elements $z_i^{-1}z_{i+1}$ the \emph{increments} of the label sequence. For each $i$, we choose a shortest word $u_i$ in $S$ representing $z_i^{-1}z_{i+1}$. We choose a single symbol $\#$ that does not belong to $S$, and call it a \emph{separator}. We place this same symbol after each word to indicate where that word ends:
\begin{equation}\label{4.8}
  u_0\#\,u_1\#\,\cdots\,u_{k_j-2}\#.
\end{equation}
If an increment is the identity, we choose the empty word, but still place the separator $\#$ after it. The separators allow us to recover each word, including any empty words, and hence each increment. Starting from $z_0$, we then recover all the remaining labels by successive multiplication.

Since
\begin{equation}\label{4.9}
  d(o,z_i^{-1}z_{i+1}o)=d(z_io,z_{i+1}o),
\end{equation}
we obtain from~\eqref{2.2} and~\eqref{4.7} the following upper bound on the total number of letters and separators:
\begin{equation}\label{4.10}
  k_j\left(\frac{8aBR}{\sqrt J}+2ab_0+b+1\right).
\end{equation}
The alphabet $S\cup\{\#\}$ is finite. For a constant $C$, the number of strings of length at most $N$ is bounded by $\exp(C(N+1))$. By including the possible choices of $z_0$ we have \eqref{4.5}.
\end{proof}

We can now complete the decay estimate. We combine the norm bound~\eqref{2.21} for each fixed label with the bound~\eqref{4.5} on the number of possible label sequences.

\begin{proof}[Proof of part~\ref{t1.4(i)} of Theorem \ref{t1.4}]
We fix $R\geqslant1$ and a nonnegative function $f\in\mathbb C[\Gamma]$ with
\begin{equation}\label{4.11}
  \operatorname{supp}f\subseteq B_w(R),\qquad \|f\|_2=1.
\end{equation}
By~\eqref{2.9}, it suffices to estimate the convolution norm for such functions. We use the notation in~\eqref{2.10} and~\eqref{2.11}:
\begin{equation}\label{4.12}
  \begin{split}
    &T=\lambda(f),\qquad W=B_w(DR),\\
    &U=P_WTP_W\big|_{\ell^2(W)},\qquad A=U^*U.
  \end{split}
\end{equation}
We decrease the localization constant $c$ in Lemma \ref{l2.1} if necessary so that $0<c\leqslant1$. By~\eqref{2.3}, we have $\|U\|\geqslant c\|T\|$. By~\eqref{2.17}, we obtain
\begin{equation}\label{4.13}
  (c\|T\|)^{2m}\leqslant\operatorname{Tr}(A^m).
\end{equation}
Note that the trace is the sum of the nonnegative weights of all closed paths of $m$ steps in $W$.

We fix $J\geqslant1$. For each $L>J$, take $m=2^L$. For $1\leqslant j\leqslant J$, we divide each path into $k_j=m/2^j$ segments of $s_j=2^j$ steps. We use the labeling map $\Phi_j$ from Lemma \ref{l3.2}. Since $\Phi_j$ satisfies~\eqref{2.19}, we obtain from Lemma \ref{l2.2} that
\begin{equation}\label{4.14}
  \|K_z^{(j)}\|\leqslant \|T\|^{2s_j-1}.
\end{equation}
Here $K_z^{(j)}(y,x)$ sums the weights of segments from $x$ to $y$ with label $z$.

We first fix $j$ and estimate the total weight of paths with a fixed label sequence $\mathbf z=(z_0,\ldots,z_{k_j-1})$. We write $v_i=x_{is_j}$ for the segment endpoints, so that $v_{k_j}=v_0$. By~\eqref{3.17} and~\eqref{3.18}, each label depends only on the vertices of its segment. We can thus sum independently over the interior vertices of each segment. Multiplying these sums and then summing over the endpoints, we obtain the total weight
\begin{equation}\label{4.15}
  \begin{split}
    \sum_{v_0,\ldots,v_{k_j-1}\in W} \prod_{i=0}^{k_j-1}K_{z_i}^{(j)}(v_{i+1},v_i) &= \operatorname{Tr}\bigl(K_{z_{k_j-1}}^{(j)}\cdots K_{z_0}^{(j)}\bigr)\\
    &\leqslant |W|\prod_{i=0}^{k_j-1}\|K_{z_i}^{(j)}\| \leqslant |W|\,\|T\|^{2m-k_j}.
  \end{split}
\end{equation}
Thus fixing the label of each segment lowers the exponent of $\|T\|$ by one for each segment.

By~\eqref{3.8}, every closed path has a good level $j\leqslant J$. For that level, its label sequence belongs to $\mathcal D_{j,m}$. In~\eqref{4.15}, we sum over all paths with these labels, including those for which $j$ is not good. Since all weights are nonnegative, the contribution from the paths for which $j$ is good is at most the trace in~\eqref{4.15}. Summing over the possible labels and levels and using~\eqref{4.5} and~\eqref{4.13}, we obtain
\begin{equation}\label{4.16}
  \begin{split}
    (c\|T\|)^{2m} &\leqslant |W|\,\|T\|^{2m} \sum_{j=1}^J |\mathcal D_{j,m}|\,\|T\|^{-k_j}\\
    &\leqslant |W|e^{C_1R}\|T\|^{2m} \sum_{j=1}^J \exp\left(k_j\left[ C_2\left(\frac{R}{\sqrt J}+1\right)-\log \|T\| \right]\right).
  \end{split}
\end{equation}
Note that the constants $C_1,C_2$ do not depend on $R,J,L$ or $f$.

Dividing both sides of~\eqref{4.16} by $(c\|T\|)^{2m}$, since $m=2^jk_j$ and $j\leqslant J$, we obtain
\begin{equation}\label{4.17}
  2m\log(1/c)\leqslant 2^{J+1}k_j\log(1/c).
\end{equation}
It follows that
\begin{equation}\label{4.18}
  1\leqslant |W|e^{C_1R} \sum_{j=1}^J \exp\left(k_j\left[ C_2\left(\frac{R}{\sqrt J}+1\right) +2^{J+1}\log(1/c)-\log \|T\| \right]\right).
\end{equation}
We keep $R,J$ and $f$ fixed, and let $L\to\infty$. Then each $k_j=2^{L-j}$ goes to infinity, while $W$ and the expression in brackets in~\eqref{4.18} remain fixed. If that expression were negative, the right-hand side of~\eqref{4.18} would go to zero, contradicting its lower bound of $1$. We conclude that
\begin{equation}\label{4.19}
  \log \|T\|\leqslant \frac{C_2R}{\sqrt J}+B_J, \qquad B_J\colonequals C_2+2^{J+1}\log(1/c).
\end{equation}
For each fixed $J$, the constant $B_J$ is independent of $R$ and $f$.

Taking the supremum over $f$ in~\eqref{4.19}, we obtain the same estimate for $\log C_w(R)$. For each fixed $J$, we divide by $R$ and let $R\to\infty$. Since $C_w(R)\geqslant1$, we obtain
\begin{equation}\label{4.20}
  0\leqslant\limsup_{R\to\infty}\frac{\log C_w(R)}R \leqslant\frac{C_2}{\sqrt J}.
\end{equation}
We now let $J\to\infty$. Thus the upper and lower decay rates for $w$ vanish.

Finally, we consider the orbit length $\ell(g)=d(o,go)$. Since $w(g)\leqslant a\ell(g)+b$ by~\eqref{2.2}, we have
\begin{equation}\label{4.21}
  B_\ell(R)\subseteq B_w(aR+b),\qquad C_\ell(R)\leqslant C_w(aR+b).
\end{equation}
Since $a$ and $b$ are fixed, the decay rates for $\ell$ also vanish. We have proved
\begin{equation}\label{4.22}
  \underline\psi_{\Gamma,w}=\psi_{\Gamma,w} =\underline\psi_{\Gamma,\ell}=\psi_{\Gamma,\ell}=0.
\end{equation}

To obtain the quantitative estimate~\eqref{1.12}, take $J=\lfloor\tfrac12\log_2R\rfloor$ in \eqref{4.19}, for sufficiently large $R$. Then $J$ is bounded below by a positive constant times $\log R$, and $2^J\leqslant\sqrt R$. Consequently, we have
\begin{equation}\label{4.23}
  \log C_w(R)\leqslant\frac{CR}{\sqrt{\log R}}
\end{equation}
for a constant $C$ independent of $R$. Thus we have proved~\eqref{1.12} for the word length. By~\eqref{4.21}, we obtain the same bound for the orbit length, as claimed in part~\ref{t1.4(i)}.
\end{proof}

\section{Unconditional completions and the Baum--Connes conjecture}\label{s5}

In this section, we prove Theorem \ref{t1.6}: if a finitely generated group $\Gamma$ has zero lower decay rate, then the inclusion from the maximal unconditional completion of the group algebra to the reduced group $C^*$-algebra, $A_\Gamma\hookrightarrow C_r^*(\Gamma)$, induces an isomorphism on $K$-theory. We combine Theorem \ref{t1.6} with Lafforgue's theorem (Theorem \ref{t5.1}) to prove part~\ref{t1.4(ii)} of Theorem \ref{t1.4}.

Let $w$ be a word length on $\Gamma$. Recall that $C_r^*(\Gamma)$ is the  operator norm closure of the group algebra $\mathbb C[\Gamma]$ in the left regular representation $\lambda$ on $\ell^2(\Gamma)$. Give $\mathbb C[\Gamma]$ the norm
\begin{equation}
  \|f\|_{\mathrm{abs}}=\|\lambda(|f|)\|, \qquad |f|(g)=|f(g)|,
\end{equation}
and let $A_\Gamma$ be its completion. This is Lafforgue's maximal unconditional completion. We first show that the regular representation defines an inclusion $A_\Gamma\hookrightarrow C_r^*(\Gamma)$.

If $0\leqslant u\leqslant v$ pointwise, then $|\lambda(u)\xi|\leqslant\lambda(v)|\xi|$, and hence $\|\lambda(u)\|\leqslant\|\lambda(v)\|$. Together with $|f+h|\leqslant|f|+|h|$, we obtain the triangle inequality for $\|\cdot\|_{\mathrm{abs}}$. Let $\delta_e$ be the unit vector at the identity. Since $\lambda(|f|)\delta_e=|f|$, $\|f\|_{\mathrm{abs}}\geqslant\|f\|_2$, so the norm is nondegenerate. Moreover, $|f*h|\leqslant|f|*|h|$ implies
\begin{equation}
  \|f*h\|_{\mathrm{abs}} \leqslant\|\lambda(|f|*|h|)\| \leqslant\|f\|_{\mathrm{abs}}\|h\|_{\mathrm{abs}}.
\end{equation}
For $f^*(g)=\overline{f(g^{-1})}$, we have $|f^*|=|f|^*$ and hence $\|f^*\|_{\mathrm{abs}}=\|f\|_{\mathrm{abs}}$. Since $\|\delta_e\|_{\mathrm{abs}}=1$, the completion is a unital Banach $*$-algebra.

Since $\|\lambda(f)\|\leqslant\|f\|_{\mathrm{abs}}$, the regular representation extends to a contractive $*$-homomorphism
\begin{equation}\label{5.3}
  \iota\colon A_\Gamma\longrightarrow C_r^*(\Gamma), \qquad \|\iota(u)\|\leqslant\|u\|_{\mathrm{abs}}.
\end{equation}
To prove injectivity, let $P_F f=1_Ff$ for finite $F\subset\Gamma$. Since $|P_Ff|\leqslant|f|$, the operator $P_F$ is a contraction on $A_\Gamma$. Since $\mathbb C[\Gamma]$ is dense, $P_Fu\to u$ as $F$ increases to $\Gamma$. The coefficients of $P_Fu$ agree with the corresponding coordinates of $\iota(u)\delta_e$, first on the group algebra and then by continuity. Thus $\iota(u)=0$ implies $P_Fu=0$ for every finite $F$, and hence $u=0$. The range of $\iota$ is dense because it contains $\lambda(\mathbb C[\Gamma])$. Hence we can regard $A_\Gamma$ as a dense Banach $*$-subalgebra of $C_r^*(\Gamma)$.

\subsection{Equality of spectra for matrices over the group algebra}\label{s5.1}

We first prove equality of spectra for every matrix over $\mathbb C[\Gamma]$ when the lower decay rate is zero. Assume
\begin{equation}\label{5.4}
  \liminf_{R\to\infty}\frac{\log C_w(R)}{R}=0.
\end{equation}
We fix $d\geqslant1$ and $Y\in M_d(\mathbb C[\Gamma])$, with every entry supported in $B_w(s)$ for some integer $s\geqslant1$.

Equip $A_\Gamma^{\oplus d}$ with the Banach space norm
\begin{equation}\label{5.5}
  \|(a_1,\ldots,a_d)\|_{A_\Gamma^{\oplus d}} =\left(\sum_{j=1}^d\|a_j\|_{\mathrm{abs}}^2\right)^{1/2}.
\end{equation}
A matrix $Y=(y_{ij})$ acts on the Banach space $A_\Gamma^{\oplus d}$ by left multiplication,
\begin{equation}\label{5.6}
  Y(a_1,\ldots,a_d) =\left(\sum_{j=1}^d y_{ij}a_j\right)_{i=1}^d.
\end{equation}
For $Y\in M_d(A_\Gamma)$, we use the operator norm of left multiplication by $Y$ as defined in~\eqref{5.6}, with respect to the norm~\eqref{5.5}. On $M_d(C_r^*(\Gamma))$ we use the operator norm on the Hilbert space $\ell^2(\Gamma)^{\oplus d}$. We write $\iota_d$ for the map obtained by applying $\iota$ in~\eqref{5.3} to each matrix entry.

Each entry $u$ of $Y^k$ is supported in $B_w(ks)$. By the definition of $C_w(ks)$,
\begin{equation}\label{5.7}
  \|u\|_{\mathrm{abs}} \leqslant C_w(ks)\|u\|_2 \leqslant C_w(ks)\|\lambda(u)\| \leqslant C_w(ks)\|\iota_d(Y)^k\|,
\end{equation}
where the middle inequality follows by applying $\lambda(u)$ to $\delta_e$. By~\eqref{5.7} and the contractivity of $\iota$ in~\eqref{5.3}, we obtain
\begin{equation}\label{5.8}
  d^{-1}\|\iota_d(Y)^k\| \leqslant\|Y^k\|_{M_d(A_\Gamma)} \leqslant d\,C_w(ks)\|\iota_d(Y)^k\|.
\end{equation}

By~\eqref{5.4}, we can choose $R_j\to\infty$ with $\log C_w(R_j)=o(R_j)$ and let $k_j=\lfloor R_j/s\rfloor$. Since $C_w$ is nondecreasing and $R_j/k_j\to s$, we have $\log C_w(k_js)/k_j\to0$. Take $k_j$-th roots in~\eqref{5.8} and use the spectral radius formula to obtain
\begin{equation}\label{5.9}
  r_{M_d(A_\Gamma)}(Y) =r_{M_d(C_r^*(\Gamma))}(\iota_d(Y)).
\end{equation}

Suppose that $\iota_d(Y)$ is invertible. The spectra of $\iota_d(Y^*Y)$ and $\iota_d(YY^*)$ lie in a common interval $[a,b]$ with $0<a\leqslant b$. We let $t=1/b$. Both $I-t\iota_d(Y^*Y)$ and $I-t\iota_d(YY^*)$ have norm at most $1-ta<1$. Their preimages belong to $M_d(\mathbb C[\Gamma])$. By~\eqref{5.9}, both preimages have spectral radius less than one in $M_d(A_\Gamma)$. Their geometric series converge in that algebra and invert $tY^*Y$ and $tYY^*$. Thus $(Y^*Y)^{-1}Y^*$ is a left inverse of $Y$, and $Y^*(YY^*)^{-1}$ is a right inverse. The left and right inverses agree, so $Y$ is invertible in $M_d(A_\Gamma)$. The converse follows by applying $\iota_d$. Apply the same argument to $zI-Y$ for every $z\in\mathbb C$. We conclude that
\begin{equation}\label{5.10}
  \begin{split}
    &\operatorname{sp}_{M_d(A_\Gamma)}(Y) =\operatorname{sp}_{M_d(C_r^*(\Gamma))}(\iota_d(Y)),\\
    &Y\in M_d(\mathbb C[\Gamma]),\qquad d\geqslant1.
  \end{split}
\end{equation}

\subsection{From equality of spectra to the \texorpdfstring{$K$}{K}-theory comparison theorem}\label{s5.2}

We now complete the proof of Theorem \ref{t1.6}.

By~\eqref{5.10}, a matrix with entries in the common dense subalgebra is invertible in one completion if and only if it is invertible in the other. We use this fact, together with approximation by matrices over the common dense subalgebra, to show that the inclusion induces a bijection on stable homotopy classes of invertible matrices, and hence an isomorphism on $K$-theory. We can also deduce this isomorphism directly from Nica's relative density theorem~\cite[Theorem~2]{MR2469024}. For completeness, we give the approximation argument.

We first prove surjectivity on $K_1$. Let $u\in\operatorname{GL}_d(C_r^*(\Gamma))$ represent a class in $K_1(C_r^*(\Gamma))$. We choose $v\in M_d(\mathbb C[\Gamma])$ such that $ \|u-v\|<\|u^{-1}\|^{-1}, $ where we use the $C^*$-norm on $M_d(C_r^*(\Gamma))$. The linear path connecting $u$ with $v$ then consists of invertible matrices over $C_r^*(\Gamma)$. By~\eqref{5.10}, $v$ is invertible over $A_\Gamma$. Thus the class of $v$ maps to the class of $u$, which proves surjectivity on $K_1$.

We next prove injectivity on $K_1$. Let $u$ and $v$ be invertible matrices over $A_\Gamma$ whose images represent the same class in $K_1(C_r^*(\Gamma))$. After adding identity blocks, we can connect them in $C_r^*(\Gamma)$ by a continuous path of invertible matrices over $C_r^*(\Gamma)$.

We choose matrices $u_0$ and $v_0$ over $\mathbb C[\Gamma]$ so close to $u$ and $v$ in the $A_\Gamma$ norm that the linear paths from $u$ to $u_0$ and from $v$ to $v_0$ consist of invertible matrices over $A_\Gamma$. Using these paths and the original homotopy, we can join  $u_0$ and $v_0$ by a continuous path $ \sigma\colon[0,1]\longrightarrow \operatorname{GL}_d(C_r^*(\Gamma)). $

We approximate $\sigma$ uniformly in the $C^*$-norm by a piecewise linear path $\tau$ of matrices over $\mathbb C[\Gamma]$, keeping the endpoints $u_0$ and $v_0$ fixed. To do this, we choose a sufficiently fine partition of $[0,1]$, approximate the values of $\sigma$ at the interior partition points, and join successive matrices by straight line segments. We choose the approximation close enough that $\tau(t)$ remains invertible over $C_r^*(\Gamma)$ for each $t$. By~\eqref{5.10}, each $\tau(t)$ is invertible over $A_\Gamma$. Since $\tau$ is piecewise linear, it is continuous in the $A_\Gamma$ norm. Joining $\tau$ to the short paths from $u$ to $u_0$ and from $v_0$ to $v$, we obtain a path of invertible matrices over $A_\Gamma$ from $u$ to $v$. This proves injectivity on $K_1$.

To prove surjectivity and injectivity on $K_0$, we use Bott periodicity to reduce to the corresponding statements on $K_1$ for the suspension algebras. We apply the approximation argument for $K_1$ to the suspension algebras. This completes the proof of Theorem \ref{t1.6}.

\subsection{Lafforgue's theorem and the Baum--Connes conjecture}\label{s5.3}

We combine Theorem \ref{t1.6} with Lafforgue's theorem (Theorem \ref{t5.1}) to prove the Baum--Connes conjecture for the groups in Theorem \ref{t1.4}.


Following Lafforgue~\cite[Definition~1.6.1]{MR1957086}, an \emph{unconditional completion} $\mathcal A(\Gamma)$ of the group algebra $\mathbb C[\Gamma]$ is a Banach algebra completion in a submultiplicative norm,
\begin{equation}
  \|f*h\|_{\mathcal A(\Gamma)} \leqslant\|f\|_{\mathcal A(\Gamma)}\|h\|_{\mathcal A(\Gamma)},
\end{equation}
such that
\begin{equation}
  |f(g)|\leqslant|h(g)|\quad(g\in\Gamma) \quad\Longrightarrow\quad \|f\|_{\mathcal A(\Gamma)}\leqslant\|h\|_{\mathcal A(\Gamma)}.
\end{equation}
Thus the norm depends only on the absolute values of the coefficients. Examples include $\ell^1(\Gamma)$ and $A_\Gamma$, with $\|f\|_{A_\Gamma}=\|\lambda_\Gamma(|f|)\|$.

\begin{theorem}[Lafforgue {\cite[Theorem~0.0.2]{MR1914617}}]\label{t5.1}
Let $\Gamma$ be a countable discrete group satisfying either of the following hypotheses.
\begin{enumerate}
\item $\Gamma$ acts properly by isometries on a complete simply connected Riemannian manifold of nonpositive sectional curvature. The sectional curvature has a uniform lower bound, and the covariant derivative of the curvature tensor has uniformly bounded norm.
\item $\Gamma$ acts properly and cocompactly by isometries on a proper $\operatorname{CAT}(0)$ space.
\end{enumerate}
For every unconditional Banach algebra completion $\mathcal A(\Gamma)$ of $\mathbb C[\Gamma]$, the assembly map for $\mathcal A(\Gamma)$
\begin{equation}\label{5.13}
  \mu_{\mathcal A}^\Gamma\colon K_*^\Gamma(\underline E\Gamma) \longrightarrow K_*(\mathcal A(\Gamma))
\end{equation}
is an isomorphism.
\end{theorem}

For an exposition, including proper cocompact actions on $\operatorname{CAT}(0)$ spaces, see~\cite[\S\,3, Theorem~3.4]{MR2153902}. By~\cite[Proposition~1.7.6]{MR1914617}, the assembly maps in~\eqref{1.1} and~\eqref{5.13} satisfy
\begin{equation}\label{5.14}
  \mu_r^\Gamma=\iota_*\circ\mu_{A_\Gamma}^\Gamma.
\end{equation}
By part~\ref{t1.4(i)} of Theorem \ref{t1.4}, the lower decay rate is zero. By Theorem \ref{t1.6}, $\iota_*$ is an isomorphism. By Theorem \ref{t5.1}, $\mu_{A_\Gamma}^\Gamma$ is an isomorphism. By~\eqref{5.14}, $\mu_r^\Gamma$ is an isomorphism. This proves part~\ref{t1.4(ii)} of Theorem \ref{t1.4}.

\subsection{The assembly map for an extension with amenable kernel}\label{s5.4}

We next prove the Baum--Connes conjecture for certain amenable extensions. We assume that the quotient satisfies one of the geometric hypotheses of Theorem \ref{t5.1} and has zero decay rate, and that the kernel has subexponential growth inside word balls of the extension.

\begin{proposition}\label{p5.2}
Let $\pi\colon E\twoheadrightarrow Q$ be a surjection of finitely generated discrete groups with amenable kernel $N$. Give $E$ a word length, and use the images of its generators for the word length on $Q$. Assume that
\begin{equation}\label{5.15}
  \log C_Q(R)=o(R),\qquad \log v(R)=o(R),\qquad v(R)=|N\cap B_E(R)|.
\end{equation}
If $Q$ satisfies either geometric hypothesis of Theorem \ref{t5.1}, then the reduced assembly map for $E$ is an isomorphism.
\end{proposition}

\begin{proof}
Let $P=E\times Q$ act on $Q$ by $(g,q)x=\pi(g)xq^{-1}$, and let $D=C_0(Q)$. The action is transitive, and the stabilizer of $e\in Q$ is the graph $\{(g,\pi(g)) \mid g\in E\}$, which is isomorphic to $E$. By~\cite[Proposition~2.3 and Theorem~2.5]{MR1836047}, $E$ satisfies the Baum--Connes conjecture if and only if $P$ satisfies the Baum--Connes conjecture with coefficients in $D$.

We consider the partial assembly map for the normal subgroup $E$ of $P$. For every finite subgroup $F\leqslant Q$, the action of $E\times F$ on $Q$ is still transitive. The stabilizer of $e$ is isomorphic to $\pi^{-1}(F)$, an amenable group because it is a finite extension of $N$. By~\cite[Corollary~9.2]{MR1821144}, $\pi^{-1}(F)$ satisfies the Baum--Connes conjecture. Applying~\cite[Theorem~2.5]{MR1836047} to this stabilizer, we see that $E\times F$ satisfies the Baum--Connes conjecture with coefficients in $D$. By~\cite[Theorem~3.3 and Corollary~3.4]{MR1836047}, it remains to prove the Baum--Connes conjecture for $Q$ with coefficients in $B=D\rtimes_r E$. The group $Q$ acts on $B$ by right translation on $Q$ and fixes the unitaries implementing $E$, since the two actions on $Q$ commute.

Let $\mathcal U=A_Q(Q,B)$ be the completion of $C_c(Q,B)$ in the unconditional norm
\begin{equation}\label{5.16}
  \|b\|_{\mathcal U} =\big\|\lambda_Q\big(q\mapsto\|b(q)\|_B\big)\big\|.
\end{equation}
The regular representation extends to a contractive homomorphism $\mathcal U\to B\rtimes_r Q$. Indeed, taking norms in each $Q$-coordinate, we bound the action of $b$ by scalar convolution with $q\mapsto\|b(q)\|_B$. The norm of this convolution operator is $\|b\|_{\mathcal U}$ by~\eqref{5.16}. We write $K_*^{\mathrm{top}}(Q;B)$ for the equivariant $K$-homology of $\underline E Q$ with coefficients in $B$ and $Q$-compact supports. By~\cite[Theorem~0.0.2]{MR1914617} and~\cite[Theorem~1.6.2 and \S\,1.8]{MR1957086}, the assembly map $K_*^{\mathrm{top}}(Q;B)\to K_*(\mathcal U)$ is an isomorphism. By~\cite[Proposition~1.7.6]{MR1914617}, its composite with $K_*(\mathcal U)\to K_*(B\rtimes_r Q)$ is the reduced assembly map for $Q$ with coefficients in $B$. We now prove that the homomorphism $\mathcal U\to B\rtimes_r Q$ induces an isomorphism on $K$-theory.

For each $x\in\Gamma$, we let $p_x=\mathbf1_{\{x\}}\in D$ be the characteristic function of the singleton $\{x\}$, and set $p=p_e$, where $e$ is the identity element of $\Gamma$. We write $u_g$ and $v_q$ for the canonical unitaries for $E$ and $Q$ in the multiplier algebras of the crossed products. The transformation groupoid of $P$ on $Q$ has stabilizer $E$ at $e$, so the reduced corner $p(B\rtimes_r Q)p$ is $C_r^*(E)$. Explicitly, $g\in E$ corresponds to $pu_gv_{\pi(g)}p$. The same elements lie in $p\mathcal U p$ and span a dense copy of $\mathbb C[E]$ there. Indeed, the coefficient of this corner at $q\in Q$ belongs to $pBp_{q^{-1}}$, the closed span of $pu_gp_{q^{-1}}$ with $\pi(g)=q$; compressing the dense algebra $C_c(E,D)$ in $B$ proves this.

We compare the two norms on $\mathbb C[E]$ using the kernel growth estimate. For $f\in\mathbb C[E]$, we let $F(q)=\sum_{\pi(g)=q}|f(g)|$. The coefficient at $q$ in the corner has norm at most $F(q)$. If $\operatorname{supp}f\subseteq B_E(R)$, then $\operatorname{supp}F\subseteq B_Q(R)$. Each fiber of $\pi$ meets $B_E(R)$ in at most $v(2R)$ points: multiplying by the inverse of one point moves the intersection into $N\cap B_E(2R)$. Hence
\begin{equation}\label{5.17}
  \begin{split}
    \|f\|_{p\mathcal U p} &\leqslant\|\lambda_Q(F)\|\\
    &\leqslant C_Q(R)\sqrt{v(2R)}\,\|f\|_2\\
    &\leqslant C_Q(R)\sqrt{v(2R)}\,\|\lambda_E(f)\|.
  \end{split}
\end{equation}
By~\eqref{5.15}, the logarithm of $C_Q(R)\sqrt{v(2R)}$ is $o(R)$. If a matrix over $\mathbb C[E]$ has entries supported in $B_E(s)$, its $k$-th power has entries supported in $B_E(ks)$. Applying~\eqref{5.17} to each entry, we obtain \eqref{5.8} with $C_Q(ks)\sqrt{v(2ks)}$ in place of $C_w(ks)$. We now repeat the spectral radius and invertibility arguments of \S\,\ref{s5.1} to obtain the analogue of~\eqref{5.10} for the two corners at every matrix size. By the homotopy argument in \S\,\ref{s5.2}, or by Nica's relative density theorem~\cite[Theorem~2]{MR2469024}, we have
\begin{equation}\label{5.18}
  K_*(p\mathcal U p)\cong K_*(C_r^*(E)).
\end{equation}

We now use Morita equivalence to extend the isomorphism~\eqref{5.18} from the corners to the full algebras. For each $x\in Q$, we choose $s_x\in E$ with $\pi(s_x)=x$, taking $s_e=e$, and we let $w_x=u_{s_x}p\in B$. Then $w_x^*w_x=p$ and $w_xw_x^*=p_x$. Thus the elements $w_xw_y^*$ form matrix units in both algebras.

For finite $S\subset Q$, we let $p_S=\sum_{x\in S}p_x$. We claim that these projections form a two-sided approximate identity in both $\mathcal U$ and $B\rtimes_r Q$. For $a\in C_c(Q,B)$, left multiplication by $p_S$ replaces $a(q)$ by $p_Sa(q)$, and right multiplication replaces it by $a(q)(q\cdot p_S)$. The projections $p_S$ form an approximate identity in $B$, as do their translates $q\cdot p_S$. Since $a$ has finite support,
\begin{equation}\label{5.19}
  \|a-p_Sa\|\longrightarrow0,\qquad \|a-ap_S\|\longrightarrow0
\end{equation}
in both completions. Multiplication by $p_S$ on either side does not increase either norm. Since $C_c(Q,B)$ is dense, both limits in~\eqref{5.19} hold for every element of either algebra.

For $J=\mathcal U$ or $B\rtimes_r Q$, we use the matrix units $w_xw_y^*$ to identify $p_SJp_S$ with $M_{|S|}(pJp)$. By~\eqref{5.18}, matrix stability, and continuity of topological $K$-theory for increasing corners, the map
\begin{equation}
  K_*(\mathcal U)\longrightarrow K_*(B\rtimes_r Q)
\end{equation}
is an isomorphism. This completes the proof of Proposition \ref{p5.2}.
\end{proof}

\section{Decay rates and the Baum--Connes conjecture for cocompact lattices}\label{s6}

In this section, we prove decay rate vanishing and the Baum--Connes conjecture for cocompact lattices in finite products of Lie groups with finitely many connected components and reductive identity component, and algebraic groups over nonarchimedean local fields with reductive algebraic identity component. We apply Theorem \ref{t1.4} to proper cocompact actions on products of symmetric spaces and Bruhat--Tits buildings. These products are proper $\operatorname{CAT}(0)$ spaces with finite asymptotic Assouad--Nagata dimension. We then use quotients with amenable kernels to treat reductive Lie groups without linearity assumptions and finite extensions of the lattices. In \S\,\ref{s7}, we determine which cocompact Lie lattices have decay rate zero and prove the Baum--Connes conjecture for a larger class that includes positive-decay lattices.

We first recall a few basic algebraic concepts  used in the statement of Theorem \ref{t6.1}.  A \emph{nonarchimedean local field} is a nondiscrete locally compact field $k$ whose topology is induced by an absolute value satisfying
\begin{equation}
  |x+y|\leqslant\max\{|x|,|y|\}.
\end{equation}
Examples include finite extensions of $\mathbb Q_p$ and fields of formal Laurent series $\mathbb F_q((t))$ over finite fields $\mathbb F_q$.

An \emph{algebraic group} $\mathbf G$ over a field $k$ is an algebraic variety over $k$ equipped with a group structure for which multiplication and inversion are morphisms of algebraic varieties defined over $k$. We work with smooth algebraic groups throughout this article. An algebraic group is called \emph{affine} if its underlying algebraic variety is affine. An algebraic group $\mathbf G$ over $k$ is called \emph{linear} if it is isomorphic over $k$ to a closed algebraic subgroup of $\mathrm{GL}_m$ for some positive integer $m$. An algebraic group is affine if and only if it is linear. Not every algebraic group is affine; for example, positive-dimensional abelian varieties are not affine.

As examples of linear algebraic groups, we consider $\mathrm{GL}_n$ and $\mathrm{SL}_n$. We write $\mathbf G(k)$ for the group of $k$-points of an algebraic group $\mathbf G$, that is, the points of $\mathbf G$ defined over $k$. If $\mathbf G$ is realized as a closed algebraic subgroup of $\mathrm{GL}_m$ over $k$, then $\mathbf G(k)$ consists of the invertible matrices with entries in $k$ satisfying the defining polynomial equations of $\mathbf G$. For instance,
\begin{equation}
  \mathrm{GL}_n(k)=\{g\in M_n(k) \mid \det(g)\neq 0\}
\end{equation}
and
\begin{equation}
  \mathrm{SL}_n(k)=\{g\in M_n(k) \mid \det(g)=1\}.
\end{equation}
By choosing different fields, we obtain groups such as $\mathrm{SL}_n(\mathbb R)$, $\mathrm{SL}_n(\mathbb C)$, and $\mathrm{SL}_n(\mathbb Q_p)$. When $k$ is a local field, we equip $\mathbf G(k)$ with the topology induced by $k$.

Recall that a  matrix $u$ is called \emph{unipotent} if $(u-I)^r=0$ for some positive integer $r$. A linear algebraic group is called unipotent if, in a faithful algebraic representation, all its elements over an algebraic closure of $k$ are unipotent. An algebraic group $\mathbf G$ over $k$ is called \emph{reductive} if it satisfies the following conditions:
\begin{enumerate}
\item $\mathbf G$ is smooth, connected, and affine;
\item after extending scalars to an algebraic closure of $k$, it has no nontrivial smooth connected normal unipotent algebraic subgroup.
\end{enumerate}
In particular, every reductive algebraic group is linear. An algebraic group $\mathbf G$ over $k$ is called \emph{semisimple} if it is smooth, connected, and affine and, after extending scalars to an algebraic closure of $k$, it has no nontrivial smooth connected solvable normal algebraic subgroup. Every semisimple algebraic group is reductive; see \cite{MR3729270}. The algebraic groups $\mathrm{GL}_n$ and $\mathrm{SL}_n$ are reductive over any field $k$, and $\mathrm{SL}_n$ is semisimple. Other examples of reductive algebraic groups include the symplectic groups $\mathrm{Sp}_{2n}$ and, when the characteristic of $k$ is not two, the special orthogonal groups $\mathrm{SO}_n$. Algebraic tori, that is, algebraic groups that become products of copies of the multiplicative group $\mathbb G_m$ over an algebraic closure of $k$, are also reductive, but nontrivial algebraic tori are not semisimple.

We also consider algebraic groups whose algebraic identity component is reductive. For an algebraic group $\mathbf G$ over $k$, we denote by $\mathbf G^\circ$ the connected component containing the identity in the Zariski topology. Since $\mathbf G^\circ$ is affine when it is reductive, and $\mathbf G/\mathbf G^\circ$ is finite, $\mathbf G$ is affine and hence linear \cite[Corollaries~2.70 and~4.10]{MR3729270}. The algebraic identity component $\mathbf G^\circ$ should not be confused with the connected component of the identity in the locally compact group $\mathbf G(k)$. When $k$ is a nonarchimedean local field, $\mathbf G(k)$ is totally disconnected, even if $\mathbf G$ is algebraically connected. For example, $\mathrm{GL}_n$ and $\mathrm{SL}_n$ are algebraically connected, so $\mathrm{GL}_n^\circ=\mathrm{GL}_n$ and $\mathrm{SL}_n^\circ=\mathrm{SL}_n$. Nevertheless, $\mathrm{GL}_n(k)$ and $\mathrm{SL}_n(k)$ are totally disconnected when $k$ is a nonarchimedean local field. An example of an algebraically disconnected group is the semidirect product $\mathbf G=\mathrm{SL}_n\rtimes(\mathbb Z/2\mathbb Z),$ where $\mathbb Z/2\mathbb Z$ is regarded as a constant algebraic group and its nontrivial element acts on $\mathrm{SL}_n$ by the algebraic automorphism $g\mapsto(g^{-1})^{\mathsf T}$. The algebraic identity component of $\mathbf G$ is $\mathrm{SL}_n$, and $\mathbf G(k)=\mathrm{SL}_n(k)\rtimes(\mathbb Z/2\mathbb Z).$

By a lattice in an algebraic group $\mathbf G$ over $k$, we mean a lattice in the locally compact group $\mathbf G(k)$ equipped with its natural topology. We can now state Theorem \ref{t6.1}.

\begin{theorem}[Cocompact lattices in products]\label{t6.1}
Let $G=G_1\times\cdots\times G_r$ be a finite product in which each factor is either
\begin{enumerate}
\item a Lie group with finitely many connected components whose identity component is reductive; or
\item $\mathbf G(k)$, where $k$ is a nonarchimedean local field and $\mathbf G$ is a smooth algebraic group over $k$ whose algebraic identity component $\mathbf G^\circ$ is reductive.
\end{enumerate}
Let $\Gamma<G$ be a cocompact lattice, and let $\Lambda$ be a discrete group containing $\Gamma$ as a subgroup of finite index. Then $\Lambda$ is finitely generated. For every word length $w$ on $\Lambda$, there are constants $C>0$ and $R_0>e$ such that
\begin{equation}\label{6.4}
  0\leqslant\log C_w(R) \leqslant CR\sqrt{\frac{\log\log R}{\log R}} \qquad(R\geqslant R_0).
\end{equation}
In particular, both the decay rate and the lower decay rate of $\Lambda$ vanish. Moreover, the reduced assembly map with trivial complex coefficients
\begin{equation}\label{6.5}
  \mu_r^\Lambda\colon K_*^\Lambda(\underline E\Lambda) \longrightarrow K_*(C_r^*(\Lambda))
\end{equation}
is an isomorphism.
\end{theorem}

We may choose different algebraic groups and different local fields in the different factors. Since semisimple algebraic groups are reductive, we may take them as factors in Theorem \ref{t6.1}. The Lie group factors include groups with finitely many connected components whose identity components are semisimple or linear reductive. They also include reductive identity components that are not linear, such as semisimple groups with infinite center.

Several important cases of Theorem \ref{t6.1} were established through earlier work on rapid decay. Building on the estimates of Lafforgue \cite{MR1774859} and Ramagge, Robertson, and Steger \cite{MR1633983}, Chatterji proved property~\textup{(RD)} for cocompact lattices acting on finite products of proper hyperbolic spaces, symmetric spaces of type $A_2$, and Bruhat--Tits buildings of type $\widetilde A_2$ \cite[Theorem~4.10]{MR1956838}. By combining Chatterji's estimate with Lafforgue's theorem, one obtains the Baum--Connes conjecture for these lattices. See \cite[Corollary~0.2]{MR1956838} and \cite[Corollary~1.6.3 and its applications]{MR1957086}. Lafforgue had previously proved the conjecture for cocompact lattices in $\mathrm{SL}_3(\mathbb Q_p)$ for every prime $p$ \cite{MR1652538}; see also \cite[Corollary~0.0.4]{MR1914617}. Chatterji and Ruane subsequently established rapid decay for all lattices in rank-one Lie groups with finite center, including noncocompact lattices \cite[Corollary~0.2]{MR2153902}. In our treatment of semisimple Lie groups with infinite center, we use a result of Chatterji, Pittet, and Saloff-Coste on the geometry of the center of a simply connected semisimple Lie group \cite[Lemma~6.3]{MR2309152}.

\subsection{Symmetric spaces and buildings}\label{s6.1}

We use symmetric spaces and Bruhat--Tits buildings to construct the proper cocompact actions needed in the proof of Theorem \ref{t6.1}. We show that these spaces and their finite products satisfy the geometric hypotheses of Theorem \ref{t1.4}.

Let $G$ be a connected linear reductive Lie group or a connected semisimple Lie group with finite center, and let $K$ be a maximal compact subgroup. With its usual invariant metric, the symmetric space $G/K$ is a proper $\operatorname{CAT}(0)$ space. The action
\begin{equation}
  g\cdot(hK)=ghK
\end{equation}
is proper and transitive, and hence cocompact. The space $G/K$ may have a Euclidean product factor.

Now we let $\mathbf G$ be a connected reductive algebraic group over a nonarchimedean local field $k$, and put $G=\mathbf G(k)$. Let $B$ be the Bruhat--Tits building of the semisimple quotient $\mathbf G/Z(\mathbf G)$, where $Z(\mathbf G)$ denotes the algebraic center of $\mathbf G$. We call $B$ the \emph{reduced Bruhat--Tits building} of $\mathbf G$.

The space $B$ is proper and $\operatorname{CAT}(0)$. It is a union of convex subspaces called \emph{apartments}, each isometric to a finite dimensional Euclidean space. Any two points lie in a common apartment. Since geodesic segments in a $\operatorname{CAT}(0)$ space are unique, every nonconstant geodesic segment in $B$ lies in an apartment and extends to a geodesic line. Moreover, $B$ has no positive-dimensional Euclidean product factor: it does not split isometrically as $Y\times\mathbb R^a$ with $a>0$.

The center $Z(G)$ acts trivially on $B$. If $Z(G)$ is noncompact, the action of $G$ on $B$ cannot be proper, since every point stabilizer contains $Z(G)$. To obtain a proper action, we introduce a Euclidean factor on which the center acts by translations. More precisely, there is a finite dimensional Euclidean vector space $E$ and a continuous homomorphism
\begin{equation}
  \nu\colon G\longrightarrow E,
\end{equation}
where $E$ is regarded as an additive group. The \emph{enlarged Bruhat--Tits building} of $\mathbf G$ is the product
\begin{equation}\label{6.8}
  X_G=B\times E,
\end{equation}
equipped with the Euclidean product metric. The action of $G$ on $X_G$ is given by
\begin{equation}\label{6.9}
  g\cdot(x,t)=(gx,t+\nu(g)).
\end{equation}
The space $X_G$ is proper and $\operatorname{CAT}(0)$, and the action in~\eqref{6.9} is proper and cocompact. The subgroup $\nu(G)$ is discrete in $E$, and $\nu(Z(G))$ is a \emph{full lattice} in $E$, meaning that it is discrete and $E/\nu(Z(G))$ is compact \cite[Lemma~3.7 and Theorem~3.8]{MR3828788}. Consequently, there is a compact set $D\subseteq E$ such that, for every $t\in E$, there exists $z\in Z(G)$ with
\begin{equation}
  t+\nu(z)\in D.
\end{equation}

For example, let $n\geqslant2$ and consider $G=\mathrm{SL}_n(k)$ or $G=\mathrm{GL}_n(k)$. In both cases, the reduced building $B$ is the Bruhat--Tits building of $\mathrm{PGL}_n(k)$. When $n=2$, this building is a tree whose apartments are geodesic lines. For $\mathrm{SL}_n(k)$, the reduced and enlarged buildings coincide, whereas for $\mathrm{GL}_n(k)$ the enlarged building is $B\times\mathbb R$. In the case $G=\mathrm{GL}_n(\mathbb Q_p)$, we can choose the real coordinate so that
\begin{equation}
  \nu(g)=-\log_p|\det g|_p,
\end{equation}
where the $p$-adic absolute value satisfies $|p|_p=p^{-1}$. For every integer $m$, the scalar matrix $p^mI_n$ acts trivially on the reduced building but acts on the enlarged building by
\begin{equation}
  p^mI_n\cdot(x,t)=(x,t+mn).
\end{equation}
This example illustrates the role of the Euclidean factor in obtaining a proper action.

By the results of Lang and Schlichenmaier \cite[Theorems~2.6, 3.3, and~3.6]{MR2200122}, the symmetric spaces $G/K$ and the enlarged Bruhat--Tits buildings in~\eqref{6.8} have finite asymptotic Assouad--Nagata dimension. Their finite products, equipped with the Euclidean product metric, are again proper $\operatorname{CAT}(0)$ spaces of finite asymptotic Assouad--Nagata dimension. Consequently, a cocompact lattice in a finite product of groups of the types considered here acts properly and cocompactly on the corresponding product of symmetric spaces and enlarged buildings. By Theorem \ref{t1.4}, we obtain the decay estimate~\eqref{1.12} and the Baum--Connes conjecture for these lattices. This includes cocompact lattices in $\mathrm{SL}_n(\mathbb Q_p)$ and $\mathrm{GL}_n(\mathbb Q_p)$ for every $n\geqslant2$ and every prime $p$.

We will also need a proper cocompact action on the reduced building $B$ when we construct a quotient of the lattice. In Lemma \ref{l6.2}, we let $K$ be the kernel of the action of $G$ on the enlarged building and put $P=G/K$. We prove that $P/Z(P)$ acts properly and cocompactly on $B$ and that only the identity fixes every point.

\begin{lemma}\label{l6.2}
We let $k$ be a nonarchimedean local field, let $\mathbf G$ be a connected reductive algebraic group over $k$, and  let $G=\mathbf G(k)$. Let $B$ and $X_G=B\times E$ be its reduced and enlarged Bruhat--Tits buildings, with translation homomorphism $\nu\colon G\to E$. We let $K$ be the kernel of the action of $G$ on $X_G$, and let $P=G/K$. Then $K$ is compact, and $\nu$ induces a continuous homomorphism $\bar\nu\colon P\to E$ with the following properties:
\begin{enumerate}
\item $P/Z(P)$ acts continuously, faithfully, properly, and cocompactly by isometries on $B$.
\item The restriction of $\bar\nu$ to $Z(P)$ is injective, and $\bar\nu(Z(P))$ is a full lattice in $E$.
\end{enumerate}
\end{lemma}

\begin{proof}
Since the action on $B\times E$ is proper, $K$ is compact. Every element of $K$ has zero translation in $E$, so $\nu$ descends to $P$. The group $P$ acts faithfully, properly, and cocompactly on $B\times E$.

We first show that the kernel of the $P$-action on $B$ is $Z(P)$. If $h\in P$ fixes $B$ pointwise, then every commutator $[g,h]$ fixes $B$ pointwise. It also acts trivially on $E$, since all elements act on $E$ by translations. Since the action on $B\times E$ is faithful, we have $[g,h]=e$ for every $g\in P$. Thus $h$ is central.

Conversely, suppose that $h\in Z(P)$. Since $h$ commutes with every element of $P$, we have
\begin{equation}
  d_B(gx,hgx)=d_B(gx,ghx)=d_B(x,hx) \qquad(g\in P,\ x\in B).
\end{equation}
Thus the continuous function $x\mapsto d_B(x,hx)$ is $P$-invariant. Since $P$ acts cocompactly on $B$, this function is bounded on $B$. By the $\operatorname{CAT}(0)$ inequality, this function is convex along every geodesic line. A bounded convex function on a line is constant. Since any two distinct points of $B$ lie on a geodesic line, $d_B(x,hx)$ is independent of $x$. If this constant were positive, then $B$ would split isometrically as a product with a nontrivial Euclidean factor \cite[II.6.15--II.6.16]{MR1744486}, contrary to the properties of the reduced building. Hence $d_B(x,hx)=0$ for every $x\in B$, so $h$ fixes $B$ pointwise.

It follows that $P/Z(P)$ acts faithfully and cocompactly on $B$. Moreover, $\bar\nu$ is injective on $Z(P)$: an element in its kernel fixes both factors of $B\times E$ and hence is the identity in $P$. Since $\bar\nu(P)=\nu(G)$ is discrete in $E$, the subgroup $\bar\nu(Z(P))$ is also discrete. It contains the full lattice $\nu(Z(G))$, because the quotient map $G\to P$ sends $Z(G)$ into $Z(P)$. Hence $E/\bar\nu(Z(P))$ is compact, so $\bar\nu(Z(P))$ is a full lattice in $E$.

To prove properness of the quotient action, we choose a compact set $D\subseteq E$ such that $E=\bar\nu(Z(P))+D$. Let $A_1,A_2\subseteq B$ be compact. Every element of $P/Z(P)$ that carries $A_1$ to meet $A_2$ has a representative $p\in P$ with $\bar\nu(p)\in D$. Such a representative belongs to
\begin{equation}\label{6.14}
  \{p\in P \mid p(A_1\times\{0\})\cap(A_2\times D)\ne\varnothing\},
\end{equation}
which is compact by properness of the action on $B\times E$. The image of the set in~\eqref{6.14} is exactly the set of quotient elements that carry $A_1$ to meet $A_2$. Hence the quotient action is proper.
\end{proof}

In order to include groups with infinite centers and finite extensions, we construct a quotient to which we can apply Theorem \ref{t1.4}. We then show that the number of elements of the kernel in a word ball of radius $R$ is bounded by a polynomial in $R$.

\subsection{Amenable kernels and the Baum--Connes conjecture}\label{s6.2}

We now extend our decay rate and Baum--Connes results to groups whose quotients satisfy the geometric hypotheses of Theorem \ref{t1.4}. We allow an amenable kernel, provided that it meets word balls of the whole group in at most polynomially many elements. We use this bound to compare the convolution constants of the group and its quotient.

For a finitely generated group $E$ with a chosen word length, we write $B_E(R)$ and $C_E(R)$ for its word balls and convolution constants. We equip each quotient of $E$ with the word length defined by the images of the chosen generators, unless we specify otherwise.

\begin{proposition}\label{p6.3}
Let $N$ be an amenable normal subgroup of a finitely generated group $E$, and let $Q=E/N$ and
\begin{equation}
  v(R)=|N\cap B_E(R)|.
\end{equation}
Then
\begin{equation}\label{6.16}
  \sqrt{v(R)}\leqslant C_E(R) \leqslant C_Q(R)\sqrt{v(2R)}.
\end{equation}
Consequently, if $Q$ has zero upper decay rate, then $E$ has zero upper decay rate if and only if
\begin{equation}\label{6.17}
  \limsup_{R\to\infty}\frac{\log v(R)}{R}=0.
\end{equation}
\end{proposition}

\begin{proof}
We let $T=N\cap B_E(R)$. The restriction of the regular representation of $E$ to $N$ is a direct sum of copies of the regular representation of $N$. Since $N$ is amenable, testing convolution by $1_T$ on normalized indicators of F{\o}lner sets we have
\begin{equation}\label{6.18}
  \|\lambda_E(1_T)\|=\|\lambda_N(1_T)\|=|T|.
\end{equation}
As $\|1_T\|_2=|T|^{1/2}$, we obtain the lower bound in~\eqref{6.16} from~\eqref{6.18}.

For the upper bound, we write $\pi\colon E\to Q$ for the quotient map. Given $f$ supported in $B_E(R)$, define
\begin{equation}
  F(q)=\sum_{\pi(g)=q}|f(g)|.
\end{equation}
For $\xi\in\ell^2(E)$, we let $\eta(q)=\|\xi|_{\pi^{-1}(q)}\|_2$. Left translation by $g$ maps the fiber over $\pi(g)^{-1}q$ bijectively onto the fiber over $q$. By the triangle inequality on this fiber, we have
\begin{equation}
  \|\lambda_E(f)\xi|_{\pi^{-1}(q)}\|_2 \leqslant\sum_{g\in E}|f(g)|\eta(\pi(g)^{-1}q) =(\lambda_Q(F)\eta)(q).
\end{equation}
Taking $\ell^2$-norms over $Q$, and using $\|\eta\|_2=\|\xi\|_2$, we obtain
\begin{equation}\label{6.21}
  \|\lambda_E(f)\|\leqslant\|\lambda_Q(F)\|.
\end{equation}
Each fiber meets $B_E(R)$ in at most $v(2R)$ points: multiplication by the inverse of any one point in the intersection sends the intersection into $N\cap B_E(2R)$. By the Cauchy--Schwarz inequality, we obtain
\begin{equation}\label{6.22}
  \|F\|_2\leqslant\sqrt{v(2R)}\,\|f\|_2.
\end{equation}
Since $\operatorname{supp}(F)\subseteq B_Q(R)$, we obtain the upper bound in~\eqref{6.16} from~\eqref{6.21}, \eqref{6.22}, and the definition of $C_Q(R)$ in~\eqref{1.6}. Taking logarithms in~\eqref{6.16} and dividing by $R$, we obtain the equivalence with~\eqref{6.17} when $Q$ has zero upper decay rate.
\end{proof}

We now adapt the proof of Proposition \ref{p5.2} in \S\,\ref{s5.4} to the case where the quotient is a subgroup of a group acting properly and cocompactly on a proper $\operatorname{CAT}(0)$ space.

\begin{lemma}\label{l6.4}
Let $\pi\colon E\to Q$ be a surjective homomorphism of finitely generated groups with amenable kernel $N$. Suppose that
\begin{equation}\label{6.23}
  \log C_Q(R)=o(R), \qquad \log|N\cap B_E(R)|=o(R).
\end{equation}
Assume that $Q$ embeds in a discrete group $W$ that acts properly and cocompactly by isometries on a proper $\operatorname{CAT}(0)$ space. Then the reduced assembly map $\mu_r^E$ is an isomorphism.
\end{lemma}

\begin{proof}
Choose a point $x$ in the space on which $W$ acts. The orbit $Wx$, with the induced metric, is uniformly locally finite, weakly geodesic, and strongly bolic. Berrick, Chatterji, and Mislin explain this construction in \cite[\S\,7]{MR2076678}. The subgroup $Q$ preserves this same $W$-orbit and acts properly on it. Thus $Q$ belongs to Lafforgue's class $\mathcal C'$.

By~\cite[Theorem~0.0.2]{MR1914617}, for every unconditional completion of $\mathbb C[Q]$, the assembly map with coefficients in any $Q$-$C^*$-algebra is an isomorphism. See also~\cite[Theorem~1.6.2 and \S\,1.8]{MR1957086}. In the proof of Proposition \ref{p5.2}, we used the geometric hypothesis on $Q$ to obtain this isomorphism for $\mathcal U$ in~\eqref{5.16} with coefficients in $B$. Since~\eqref{6.23} is precisely the growth assumption~\eqref{5.15}, we can now follow the rest of the proof of Proposition \ref{p5.2}.
\end{proof}

\subsection{A geometric quotient of a product lattice}\label{s6.3}

Let $G$ be a finite product whose factors are Lie groups or groups $\mathbf G_j(k_j)$ of points of algebraic groups over nonarchimedean local fields. We assume that each Lie group factor has finitely many connected components and that its identity component is reductive. We assume that each algebraic identity component $\mathbf G_j^\circ$ is reductive. The algebraic groups and local fields may vary among the factors. Let $\Gamma\leqslant G$ be a cocompact lattice.

We now construct a finite index subgroup $H\leqslant\Gamma$ and a quotient $L$ of $H$ to which we can apply Theorem \ref{t1.4}. The group $L$ will act properly and cocompactly by isometries on a product of symmetric spaces and Bruhat--Tits buildings with no Euclidean factor. We first replace each Lie group factor by its identity component and each algebraic factor $\mathbf G_j(k_j)$ by $\mathbf G_j^\circ(k_j)$. Denote the product of these subgroups by $G^+$ and set $H=\Gamma\cap G^+$, as in~\eqref{6.30}. For the connected Lie group factors, we divide out their maximal connected compact semisimple normal subgroups. For the nonarchimedean factors, we divide out the compact kernels of their enlarged building actions, as in Lemma \ref{l6.2}. Let $P$ be the product of these quotients. We define $L$ to be the image of $H$ in $P/Z(P)$.

A quotient map need not preserve discreteness. To prove that the action of $L$ is proper, we use Lemma \ref{l6.5} to show that $L$ is discrete in $P/Z(P)$.

\begin{lemma}\label{l6.5}
Let $P$ be a locally compact group, let $Z$ be a closed central subgroup, and let $\Delta<P$ be a finitely generated cocompact lattice. Suppose that $P/Z$ acts continuously, faithfully, and cocompactly by isometries on a complete $\operatorname{CAT}(0)$ space $X$. Assume that every nonconstant geodesic segment in $X$ extends to a geodesic line and that $X$ has no Euclidean factor. Then the image of $\Delta$ in $P/Z$ is discrete and cocompact.
\end{lemma}

\begin{proof}
We write $\pi\colon P\to P/Z$ for the quotient map. We choose a compact set $K\subseteq P$ with $P=\Delta K$. Its image is a compact set whose translates by $\pi(\Delta)$ cover $P/Z$. In particular, $\pi(\Delta)$ acts cocompactly on $X$.

We choose an identity neighborhood $O$ in $P$ with $O\cap\Delta=\{e\}$, and choose a finite generating set $S$ for $\Delta$. By continuity of the commutator maps, we can choose an identity neighborhood $U$ such that
\begin{equation}
  [U,s]\subseteq O\qquad(s\in S).
\end{equation}
Suppose that $\delta\in\Delta$ and $\pi(\delta)\in\pi(U)$. We write $\delta=zu$ with $z\in Z$ and $u\in U$. For every $s\in S$,
\begin{equation}
  [\delta,s]=[u,s]\in O\cap\Delta=\{e\}.
\end{equation}
Thus $\delta$ centralizes $\Delta$.

We consider the function
\begin{equation}\label{6.26}
  x\longmapsto d_X(x,\pi(\delta)x).
\end{equation}
Since $\pi(\delta)$ commutes with every element of $\pi(\Delta)$, the function in~\eqref{6.26} is invariant under the cocompact action of $\pi(\Delta)$ and hence is bounded. By the $\operatorname{CAT}(0)$ inequality, its restriction to any geodesic line is convex. A bounded convex function on a line is constant. Since every nonconstant geodesic segment extends to a line, the function is constant on $X$. If this constant were positive, then $X$ would split isometrically as a product with a nontrivial Euclidean factor \cite[II.6.15--II.6.16]{MR1744486}. Since $X$ has no such factor, we conclude that $\pi(\delta)$ fixes every point of $X$. Since the action is faithful, $\pi(\delta)=e$.

We have proved
\begin{equation}\label{6.27}
  \pi(\Delta)\cap\pi(U)=\{e\}.
\end{equation}
The quotient map is open, so $\pi(U)$ is an identity neighborhood. By~\eqref{6.27}, $\pi(\Delta)$ is discrete. Since $P=\Delta K$ with $K$ compact, we have $P/Z=\pi(\Delta)\pi(K)$, so $\pi(\Delta)$ is cocompact.
\end{proof}

We now construct a quotient to which we can apply Theorem \ref{t1.4}. We also show that the quotient map has an amenable kernel whose intersections with word balls have polynomial size.

\begin{lemma}\label{l6.6}
Let $G=G_1\times\cdots\times G_r$ be a finite product. Assume that each factor is either a Lie group with finitely many connected components whose identity component is reductive, or a group $\mathbf G_j(k_j)$, where $k_j$ is a nonarchimedean local field and $\mathbf G_j$ is a smooth algebraic group over $k_j$ whose algebraic identity component is reductive. The algebraic groups and local fields may vary among the factors.

Let $\Gamma<G$ be a cocompact lattice. Then there are a finitely generated subgroup $H\leqslant\Gamma$ of finite index and a surjective homomorphism
\begin{equation}\label{6.28}
  \pi\colon H\longrightarrow L
\end{equation}
with amenable kernel $V=\ker\pi$ such that
\begin{enumerate}
\item $L$ acts properly and cocompactly by isometries on a proper $\operatorname{CAT}(0)$ space $X$ of finite asymptotic Assouad--Nagata dimension.

\item For every word length $w$ on $H$, there are constants $D>0$ and $k\geqslant0$ such that
\begin{equation}\label{6.29}
  |V\cap B_w(R)|\leqslant D(1+R)^k \qquad(R\geqslant0),
\end{equation}
where $B_w(R)=\{h\in H \mid w(h)\leqslant R\}$.
\end{enumerate}
\end{lemma}

\begin{proof}
We replace each Lie group factor of $G$ by its identity component and each algebraic factor $\mathbf G_j(k_j)$ by $\mathbf G_j^\circ(k_j)$. The product $G^+$ of these subgroups is open and has finite index in $G$. We let
\begin{equation}\label{6.30}
  H=\Gamma\cap G^+.
\end{equation}
Then $H$ has finite index in $\Gamma$ and is a cocompact lattice in $G^+$. The factors of $G^+$ are compactly generated, so $H$ is finitely generated.

For each Lie group factor,  we take its maximal connected compact semisimple normal subgroup. For each nonarchimedean factor, take the kernel of its action on its enlarged Bruhat--Tits building. Let $C$ be the product of these compact normal subgroups. We let $P=G^+/C$, and let $\Delta$ be the image of $H$ in $P$. Since $C$ is compact, the quotient map is proper. Thus $\Delta$ is discrete and cocompact in $P$, and $F=H\cap C$ is finite.

We let $Z=Z(P)$. Each real factor of $P/Z$ is an adjoint semisimple Lie group without compact factors. By the construction of symmetric spaces in \S\,\ref{s6.1} and Lemma \ref{l6.2}, $P/Z$ acts faithfully, properly, and cocompactly on a product $X$ of symmetric spaces of noncompact type and reduced Bruhat--Tits buildings. The space $X$ is proper and $\operatorname{CAT}(0)$; every nonconstant geodesic segment extends to a line, and $X$ has no Euclidean factor. By~\cite[Theorems~2.6, 3.3, and~3.6]{MR2200122}, $X$ has finite asymptotic Assouad--Nagata dimension. By Lemma \ref{l6.5}, the image $L$ of $\Delta$ in $P/Z$ is a cocompact lattice. Thus $L$ acts properly and cocompactly on $X$.

Let $V$ be the kernel of $H\to L$. We have an exact sequence
\begin{equation}
  1\longrightarrow F\longrightarrow V \longrightarrow\Delta\cap Z\longrightarrow1.
\end{equation}
The group $F$ is finite and $\Delta\cap Z$ is abelian, so $V$ is amenable. We now count its elements using the word length on $H$.

We write $P_\infty$ for the product of the real Lie factors of $P$. Since its Lie algebra is reductive, its universal covering group has the form
\begin{equation}
  \widetilde P_\infty=\mathbb R^a\times S,
\end{equation}
where $S$ is simply connected and semisimple. We lift the real coordinates of a finite symmetric generating set of $H$ to $\widetilde P_\infty$. Each word of length at most $R$ gives a product of these lifts at distance at most $cR$ from the identity in a fixed left-invariant product Riemannian metric.

If the word represents an element of $V$, its real image is central. The product of lifts then lies in $\mathbb R^a\times Z(S)$. Indeed, its commutator with a variable element of the connected covering group lies in the discrete covering kernel. By connectedness and continuity, this commutator is trivial.

The $\mathbb R^a$ component of the product of lifts is the sum of the $\mathbb R^a$ components of its factors. Since we fixed the lifts of the generators and the word has length at most $R$, each coordinate of this sum has absolute value at most $CR$, for a constant $C$ independent of the word and $R$. Thus the possible $\mathbb R^a$ components lie in
\begin{equation}\label{6.33}
  [-CR,CR]^a.
\end{equation}
We can cover the cube in~\eqref{6.33} by at most $C'(1+R)^a$ translates of the fixed compact cube $[0,1]^a$. Chatterji, Pittet, and Saloff-Coste proved that $Z(S)$ is undistorted in $S$ \cite[Lemma~6.3]{MR2309152}. Since $Z(S)$ is a finitely generated abelian group, the possible central coordinates lie in a word ball of radius $O(R)$ containing polynomially many elements. It follows that the possible real images lie in polynomially many translates of a fixed compact subset of $Z(P_\infty)$.

The nonarchimedean coordinates satisfy similar bounds. For each such factor $P_j$ of $P$, we let $\bar\nu_j\colon P_j\to E_j$ be the translation homomorphism in Lemma \ref{l6.2}, and let $d_j=\dim E_j$. Give $E_j$ a Euclidean norm. The homomorphism $\bar\nu_j$ is injective on $Z(P_j)$, and its image $\bar\nu_j(Z(P_j))$ is a full lattice in $E_j$.

Since $\bar\nu_j$ is a homomorphism and we fixed finitely many generators of $H$, the $j$th coordinate $g_j$ of a word of length at most $R$ satisfies
\begin{equation}
  \|\bar\nu_j(g_j)\|\leqslant c_jR.
\end{equation}
If the word represents an element of $V$, then $g_j\in Z(P_j)$. A ball of radius $c_jR$ in $E_j$ contains at most $D_j(1+R)^{d_j}$ points of the lattice $\bar\nu_j(Z(P_j))$. Since $\bar\nu_j$ is injective on $Z(P_j)$, there are at most $D_j(1+R)^{d_j}$ possible values of $g_j$. Taking the product over the nonarchimedean factors, we obtain a polynomial bound for their possible central coordinates.

Combining the bounds for the real and nonarchimedean factors, we see that the images of $V\cap B_H(R)$ lie in at most $D_0(1+R)^k$ translates of a fixed compact subset $K$ of $Z$. Since $\Delta$ is discrete, the number of lattice elements in each translate is uniformly bounded. If $\delta_0\in\Delta\cap zK$, multiplication by $\delta_0^{-1}$ injects $\Delta\cap zK$ into the finite set $\Delta\cap K^{-1}K$. Each element of $\Delta$ has at most $|F|$ preimages in $H$. Consequently, we have
\begin{equation}
  |V\cap B_H(R)|\leqslant D(1+R)^k.
\end{equation}
Since word lengths associated with different finite generating sets are quasi-isometric to each other, the number of elements of $V$ in a word ball of radius $R$ in $H$ is bounded by a polynomial in $R$ for every finite generating set of $H$.
\end{proof}

\subsection{Finite extensions and the product theorem}\label{s6.4}

We complete the proof of Theorem \ref{t6.1} by proving the decay rate vanishing and the Baum--Connes conjecture for a group $\Lambda$ that contains the cocompact lattice $\Gamma$ as a subgroup of finite index.

In \S\,\ref{s6.3}, we constructed a finite index subgroup $H\leqslant\Gamma$ and a quotient $L$ of $H$. The group $L$ acts properly and cocompactly by isometries on a space $X$, which is a product of symmetric spaces and Bruhat--Tits buildings with no Euclidean factor. This space is proper and $\operatorname{CAT}(0)$ and has finite asymptotic Assouad--Nagata dimension.

Since $H$ has finite index in $\Lambda$, the set of cosets $\Lambda/H$ is finite. We use the action of $\Lambda$ on this set to embed a quotient of $\Lambda$ into a group acting on a finite product of copies of $X$.

\begin{proof}[Proof of Theorem \ref{t6.1}]
We choose $H\to L$, with kernel $V$, and $X$ as in Lemma \ref{l6.6}. We let $d=[\Lambda:H]$ and choose left coset representatives $t_1=e,t_2,\ldots,t_d$. For $g\in\Lambda$, we write
\begin{equation}\label{6.36}
  gt_i=t_{\sigma_g(i)}h(g,i), \qquad h(g,i)\in H.
\end{equation}
By the identity
\begin{equation}
  h(g_1g_2,i)=h(g_1,\sigma_{g_2}(i))h(g_2,i)
\end{equation}
we obtain a homomorphism
\begin{equation}\label{6.38}
  \Theta\colon\Lambda\longrightarrow W=L^d\rtimes S_d.
\end{equation}
Here $\sigma_g$ permutes the coordinates, and the image of $h(g,i)$ in $L$ acts from coordinate $i$ to coordinate $\sigma_g(i)$.

Let $N=\ker\Theta$, and identify $Q=\Lambda/N$ with the image of $\Theta$. Since $t_1=e$, every element of $N$ lies in $H$ and maps to the identity in $L$. Thus $N\subseteq V$, so $N$ is amenable. By finite index word comparison, there exist constants $a,b$ such that
\begin{equation}\label{6.39}
  H\cap B_\Lambda(R)\subseteq B_H(aR+b).
\end{equation}
By~\eqref{6.39} and~\eqref{6.29} in Lemma \ref{l6.6}, $|N\cap B_\Lambda(R)|$ grows at most polynomially. Since $H$ is finitely generated and has finite index in $\Lambda$, the group $\Lambda$ is finitely generated.

The group $W$ acts properly and cocompactly on $X^d$, using the coordinate actions of $L$ and permutations of the factors. The space $X^d$ is proper and $\operatorname{CAT}(0)$ and has finite asymptotic Assouad--Nagata dimension. Applying Theorem \ref{t1.4} to $W$, we obtain~\eqref{1.12} for its word length.

We choose a word length on $W$ and give $Q$ the quotient word length from $\Lambda$. Since $Q$ is finitely generated, there is $c\geqslant1$ such that
\begin{equation}
  B_Q(R)\subseteq B_W(cR).
\end{equation}
The restriction of the regular representation of $W$ to $Q$ is a direct sum of copies of the regular representation of $Q$. Hence
\begin{equation}\label{6.41}
  C_Q(R)\leqslant C_W(cR).
\end{equation}
Replacing $R$ by $cR$ changes the right-hand side of~\eqref{1.12} by at most a constant factor for sufficiently large $R$. By~\eqref{6.41}, we obtain~\eqref{6.4} for $Q$.

By Proposition \ref{p6.3},
\begin{equation}\label{6.42}
  0\leqslant\log C_\Lambda(R) \leqslant\log C_Q(R) +\tfrac12\log|N\cap B_\Lambda(2R)|.
\end{equation}
By~\eqref{6.29} and~\eqref{6.39}, the last term in~\eqref{6.42} is $O(\log(2+R))$. We absorb this term into the bound in~\eqref{6.4}. Dividing by $R$, we see that both decay rates vanish.

Finally, $Q$ is a subgroup of the group $W$ acting properly and cocompactly on $X^d$, and
\begin{equation}\label{6.43}
  \log C_Q(R)=o(R), \qquad \log|N\cap B_\Lambda(R)|=o(R).
\end{equation}
By~\eqref{6.43}, we can apply Lemma \ref{l6.4} to conclude that $\mu_r^\Lambda$ is an isomorphism.
\end{proof}

Taking a single real Lie factor in Theorem \ref{t6.1}, we obtain Theorem \ref{t1.1} and the word length assertion of Theorem \ref{t1.3}. To finish the orbit length assertion, suppose that $G$ is connected. We choose a maximal compact subgroup $K<G$ and any $G$-invariant Riemannian metric on $G/K$. This metric is complete. The action of $\Gamma$ is proper since $K$ is compact, and cocompact since $\Gamma\backslash G$ is compact. For the orbit length $\ell(\gamma)=d(o,\gamma o)$, by the \v{S}varc--Milnor lemma \cite[Proposition~I.8.19]{MR1744486}, there exist constants $a,b$ such that
\begin{equation}\label{6.44}
  B_\ell(R)\subseteq B_w(aR+b).
\end{equation}
By~\eqref{6.44} and the word length estimate~\eqref{1.10}, we obtain the same bound for the orbit length, including when $Z(G)$ is infinite.

\subsection{Algebraic groups with reductive affine part}\label{s6.5}

We extend Theorem \ref{t6.1} to algebraic groups over finite extensions of $\mathbb Q_p$ whose connected affine part is reductive. We construct a proper cocompact action of an open subgroup of finite index on the enlarged building of the connected affine part. Since the kernel of this action is compact, we can use the same quotients as in the proof of Theorem \ref{t6.1}.

Let $k$ be a field of characteristic zero and let $\mathbf G$ be an algebraic group over $k$. By Chevalley's theorem, there exists a largest connected normal affine subgroup $\mathbf H=(\mathbf G^\circ)_{\mathrm{aff}}$ of the identity component and an exact sequence
\begin{equation}
  1\longrightarrow\mathbf H \longrightarrow\mathbf G^\circ \longrightarrow\mathbf A \longrightarrow1,
\end{equation}
where $\mathbf A$ is an \emph{abelian variety}, that is, a connected projective algebraic group \cite[Theorem~2]{MR3645068}. We call $\mathbf H$ the \emph{connected affine part} of $\mathbf G$. Affine algebraic groups are linear, so this agrees with the connected linear part. If $\mathbf G^\circ$ is reductive, then $\mathbf H=\mathbf G^\circ$ and $\mathbf A$ is trivial. Requiring only $\mathbf H$ to be reductive allows $\mathbf A$ to be nontrivial. Here $\mathbf G(k)$ denotes the points of $\mathbf G$ defined over $k$. When $k$ is a local field, we give $\mathbf G(k)$ the topology induced by $k$ in affine coordinate charts.

\begin{lemma}\label{l6.7}
Let $k$ be a finite extension of $\mathbb Q_p$, let $\mathbf G$ be an algebraic group over $k$, and suppose that $\mathbf H=(\mathbf G^\circ)_{\mathrm{aff}}$ is reductive. We let $H=\mathbf H(k)$, and let $C_H$ be the compact kernel of the action of $H$ on its enlarged Bruhat--Tits building. There are an open subgroup $P\leqslant\mathbf G(k)$ of finite index and a compact normal subgroup $C\lhd P$ such that
\begin{equation}\label{6.46}
  P/C\cong H/C_H
\end{equation}
as topological groups. In particular, $P$ acts properly and cocompactly on the enlarged building of $H$.
\end{lemma}

\begin{proof}
By the Rosenlicht decomposition, there is a connected central algebraic subgroup $\mathbf J\leqslant\mathbf G^\circ$ such that
\begin{equation}
  \mathbf G^\circ=\mathbf H\mathbf J, \qquad \mathbf T:=\mathbf J_{\mathrm{aff}}\subseteq Z(\mathbf H)
\end{equation}
\cite[Theorem~1 and Theorem~5.1.1]{MR3645068}. The group $\mathbf T$ is a torus, since it is a connected affine subgroup of the center of the reductive group $\mathbf H$. Here a torus is an algebraic group that becomes a product of copies of the multiplicative group $\mathbb G_m$ over an algebraic closure, with $\mathbb G_m(k)=k^\times$. The quotient $\mathbf J/\mathbf T$ is an abelian variety.

We let $J=\mathbf J(k)$ and $T=\mathbf T(k)$. The group $\mathbf H\times\mathbf J$ acts transitively on $\mathbf G^\circ$ by multiplication. Borel and Serre show that the induced action on $k$-points has finitely many orbits \cite[Corollary~6.4]{MR181643}. These orbits are the cosets of $HJ$, so $HJ$ has finite index in $\mathbf G^\circ(k)$. The multiplication homomorphism is smooth, so its map on $k$-points is open. Hence $HJ$ is open and has finite index in $\mathbf G(k)$ as well.

The smooth quotient homomorphism $\mathbf J\to\mathbf J/\mathbf T$ also induces an open map on $k$-points. It identifies $J/T$ with an open subgroup of $(\mathbf J/\mathbf T)(k)$. The group $(\mathbf J/\mathbf T)(k)$ is compact because $\mathbf J/\mathbf T$ is projective. An open subgroup is also closed, so $J/T$ is compact.

We choose a compact open subgroup $K\leqslant J$; such subgroups exist in every totally disconnected locally compact group. Since $J$ is abelian, $TK$ is a subgroup. The quotient $J/TK$ is compact and discrete, hence finite. As $T\subseteq H$, the subgroup
\begin{equation}
  P=HK
\end{equation}
has finite index in $HJ$. Since $H$ is closed and $K$ is compact, $P$ is closed. A closed subgroup of finite index is open, so $P$ is open in $\mathbf G(k)$. The subgroup $K$ is central in $P$.

The compact central subgroup $H\cap K$ acts trivially on the enlarged building of $H$. Indeed, it fixes the reduced building, and its image under the translation homomorphism into the Euclidean factor is a compact subgroup of a real vector space, hence trivial. Thus $H\cap K\subseteq C_H$, and the formula
\begin{equation}\label{6.49}
  P\longrightarrow H/C_H,\qquad hk\longmapsto hC_H \quad(h\in H,\ k\in K)
\end{equation}
defines a continuous surjective homomorphism with compact kernel $C=KC_H$. From the topological isomorphism $P/K\cong H/(H\cap K)$ we obtain~\eqref{6.46}. Via~\eqref{6.49}, $P$ acts properly and cocompactly on the enlarged building of $H$.
\end{proof}

\begin{corollary}\label{c6.8}
The conclusions of Theorem \ref{t6.1} remain valid if we also allow factors $\mathbf G(k)$, where $k$ is a finite extension of $\mathbb Q_p$ and $\mathbf G$ is an algebraic group whose connected affine part $(\mathbf G^\circ)_{\mathrm{aff}}$ is reductive. This includes disconnected algebraic groups. We may mix these factors with the Lie group and nonarchimedean factors of Theorem \ref{t6.1}, and the conclusions still hold for every finite extension of a cocompact lattice in any such product.
\end{corollary}

\begin{proof}
For each new factor, we choose $P$ and $C$ as in Lemma \ref{l6.7}. We restrict the product to these open subgroups of finite index and divide out their compact kernels. The quotient of each new factor is $H/C_H$, exactly the quotient of a connected reductive group used in Lemma \ref{l6.2}. By Lemma \ref{l6.2}, we can use the action of $H/C_H$ on the reduced building and the translation homomorphism on its center as in the proof of Lemma \ref{l6.6}.

The image of the lattice under the quotient by the compact kernels is again a cocompact lattice, and the kernel on the lattice is finite. Arguing as in the proof of Lemma \ref{l6.6}, we obtain a quotient as in~\eqref{6.28} and the polynomial bound~\eqref{6.29} for its kernel. Lifting through a finite kernel multiplies the bound by at most the order of that kernel. By the finite extension argument in the proof of Theorem \ref{t6.1}, we obtain~\eqref{6.4} and the bijectivity of the reduced assembly map~\eqref{6.5}.
\end{proof}

An extension of an abelian variety by a torus is called a \emph{semi-abelian variety}. Such an extension need not split. For example, let $k$ be a finite extension of $\mathbb Q_p$, let $E$ be an elliptic curve over $k$, and choose a nonsplit extension
\begin{equation}
  1\longrightarrow\mathbb G_m \longrightarrow\mathbf J \longrightarrow E \longrightarrow1.
\end{equation}
Such extensions exist by the classification in \cite[Proposition~5.4.10]{MR3645068}. For $n\geqslant2$, the group $\mathrm{SL}_n\times\mathbf J$ has connected affine part $\mathrm{SL}_n\times\mathbb G_m$, which is reductive, and quotient $E$. It is not a linear algebraic group, but we can apply Corollary \ref{c6.8} to cocompact lattices in its group of $k$-points and to products containing this factor.

\section{Decay rate vanishing and the Baum--Connes conjecture}\label{s7}

In this section, we characterize decay rate vanishing for cocompact lattices in Lie groups with finitely many connected components. We also prove the Baum--Connes conjecture for a larger class in which the noncompact semisimple part commutes with the solvable radical. Under the hypotheses of Theorem \ref{t7.5}, the radical may have exponential growth and the lattice may have positive lower decay rate.

Let $G$ be a Lie group with finitely many connected components, and let $\mathfrak g$ be its Lie algebra. The \emph{solvable radical} $\mathfrak r$ of $\mathfrak g$ is its largest solvable ideal. The corresponding closed connected subgroup $R_G<G^\circ$ is the largest connected normal solvable subgroup of $G^\circ$; we call it the \emph{solvable radical} of $G^\circ$. Choose a Levi decomposition
\begin{equation}\label{7.1}
  \mathfrak g =\mathfrak r\rtimes (\mathfrak s_{\mathrm c}\oplus\mathfrak s_{\mathrm{nc}}).
\end{equation}
Here a Levi factor is a semisimple subalgebra complementary to $\mathfrak r$. The algebra $\mathfrak s_{\mathrm c}$ is the sum of the simple ideals whose simply connected Lie groups are compact, and $\mathfrak s_{\mathrm{nc}}$ is the sum of the remaining simple ideals. The condition
\begin{equation}\label{7.2}
  [\mathfrak s_{\mathrm{nc}},\mathfrak r]=0
\end{equation}
means that the noncompact semisimple part commutes with the solvable radical. Since Levi factors are conjugate, condition~\eqref{7.2} is independent of the choice of Levi decomposition in~\eqref{7.1}.

We let $S_{\mathrm c}$ be the connected compact semisimple subgroup with Lie algebra $\mathfrak s_{\mathrm c}$, and let
\begin{equation}\label{7.3}
  A=R_GS_{\mathrm c},\qquad \mathfrak a=\mathfrak r\rtimes\mathfrak s_{\mathrm c}.
\end{equation}
The subgroup $A$ is closed, connected, amenable, and normal in $G$. It is the largest connected normal amenable subgroup of $G^\circ$, and we call it the \emph{connected amenable radical}. The quotient
\begin{equation}
  L=G^\circ/A
\end{equation}
is semisimple and has no compact factors; its center may be infinite.

We say that a connected Lie group has \emph{polynomial growth} if the Haar measures of balls in a left-invariant Riemannian metric have a polynomial upper bound in the radius. This property does not depend on the metric. Guivarc'h and Jenkins proved that a connected Lie group has polynomial growth precisely when its Lie algebra is of \emph{type~\textup{(R)}}: for every element $x$, all eigenvalues of the map $\operatorname{ad}(x)$, defined by $\operatorname{ad}(x)y=[x,y]$, have real part zero. Otherwise the group has exponential growth \cite{MR369608,MR349895}.

\begin{theorem}[Characterization of decay rate vanishing]\label{t7.1}
Let $\Gamma$ be a cocompact lattice in a Lie group $G$ with finitely many connected components. Let the solvable radical $\mathfrak r$, the noncompact semisimple part $\mathfrak s_{\mathrm{nc}}$, and the connected amenable radical $A$ be as in~\eqref{7.1} and~\eqref{7.3}. Then the following conditions are equivalent:
\begin{enumerate}[ref=\textup{(\arabic*)}]
\item $\Gamma$ has zero lower decay rate;
\item $\Gamma$ has zero upper decay rate;
\item\label{t7.1(3)} $[\mathfrak s_{\mathrm{nc}},\mathfrak r]=0$ and the connected amenable radical $A$ has polynomial growth.
\end{enumerate}
When these conditions hold, every discrete group $\Lambda$ containing $\Gamma$ as a subgroup of finite index satisfies the Baum--Connes conjecture. Moreover, for every word length $w$ on $\Lambda$, there are constants $C>0$ and $R_0>e$ such that
\begin{equation}\label{7.5}
  0\leqslant\log C_w(R) \leqslant CR\sqrt{\frac{\log\log R}{\log R}} \qquad(R\geqslant R_0).
\end{equation}
If condition~\ref{t7.1(3)} fails, then $\Gamma$ has positive lower decay rate.
\end{theorem}

Condition~\ref{t7.1(3)} of Theorem \ref{t7.1} is equivalent to the assertion that the universal covering group of $G^\circ$ is a product of a connected semisimple Lie group and a connected Lie group of polynomial growth. Chatterji, Pittet, and Saloff-Coste characterized the same class of connected Lie groups by property~\textup{(RD)} \cite[Theorem~0.1]{MR2309152}. Here we characterize decay rate vanishing for their cocompact lattices.

\subsection{The quotient by the amenable radical}\label{s7.1}

We let $\Gamma<G$ be as in Theorem \ref{t7.1}. We write $\pi\colon G^\circ\to L=G^\circ/A$ for the quotient map and let $\mathfrak l=\mathfrak g/\mathfrak a$. Since $A$ is normal in $G$, conjugation induces a homomorphism
\begin{equation}\label{7.6}
  \rho\colon G\longrightarrow\operatorname{Aut}(\mathfrak l).
\end{equation}
We use the subgroups
\begin{equation}\label{7.7}
  \Gamma_0=\Gamma\cap G^\circ,\qquad N=\Gamma\cap A,\qquad V=\ker(\rho|_\Gamma),\qquad Q=\rho(\Gamma).
\end{equation}
The subgroup $\Gamma_0$ has finite index in $\Gamma$. We will apply Theorem \ref{t1.4} to $Q$ and estimate the number of elements of $V$ in word balls of $\Gamma$.

\begin{lemma}\label{l7.2}
The subgroup $N$ is a cocompact lattice in $A$, and $\pi(\Gamma_0)$ is a cocompact lattice in $L$. The group $N$ is virtually polycyclic; in particular, every subgroup of $N$ is finitely generated. The group $V$ is amenable, and $Q$ acts properly and cocompactly by isometries on a proper $\operatorname{CAT}(0)$ space of finite asymptotic Assouad--Nagata dimension.
\end{lemma}

\begin{proof}
By Auslander's theorem in the form of~\cite[Corollary~1.4 and Theorem~2.6]{MR3358545}, $N=\Gamma_0\cap A$ is a lattice in $A$ and $\pi(\Gamma_0)$ is discrete in $L$. Since $\Gamma_0\backslash G^\circ$ is compact, both lattices are cocompact.

For completeness, $N$ is virtually polycyclic because $A$ is an extension of a compact group by a connected solvable group. More explicitly, by Auslander's theorem~\cite[Theorem~8.24]{MR507234}, the identity component of the closure of the image of $N$ in $A/R_G$ is a torus. The inverse image of this torus in $A$ is a connected solvable subgroup, and its intersection with $N$ has finite index in $N$. A discrete subgroup of a connected solvable Lie group is polycyclic \cite[Corollary~3.9]{MR507234}. A polycyclic group admits a finite subnormal series with cyclic quotients, and every subgroup of a virtually polycyclic group is finitely generated.

Let $X$ be the symmetric space of noncompact type associated to $\mathfrak l$; take a point if $\mathfrak l=0$. The group $L/Z(L)$ acts faithfully, properly, and cocompactly on $X$. Geodesic segments in $X$ extend to lines, and $X$ has no Euclidean factor. Apply Lemma \ref{l6.5} to the cocompact lattice $\pi(\Gamma_0)<L$. It follows that $\rho(\Gamma_0)$ is discrete and cocompact in $L/Z(L)$. The group $L/Z(L)$ has finite index in $\operatorname{Aut}(\mathfrak l)$, which also acts properly on $X$. Thus $Q$, which contains $\rho(\Gamma_0)$ as a subgroup of finite index, acts properly and cocompactly on $X$. By~\cite[Theorem~3.6]{MR2200122}, $X$ has finite asymptotic Assouad--Nagata dimension, as in \S\,\ref{s6.1}.

Finally, $V\cap\Gamma_0$ maps under $\pi$ into the abelian group $Z(L)$ and has kernel $N$. The group $N$ is amenable, so $V\cap\Gamma_0$ is amenable. It has finite index in $V$, and hence $V$ is amenable.
\end{proof}

We record a consequence of the finite index argument in \S\,\ref{s6.4} for use in the proofs of Theorem \ref{t7.1} and Theorem \ref{t7.5}.

\begin{lemma}\label{l7.3}
Let $H$ be a finitely generated group, and let $\varphi\colon H\to L_0$ be a surjective homomorphism with amenable kernel $K$. Suppose that $L_0$ acts properly and cocompactly by isometries on a proper $\operatorname{CAT}(0)$ space of finite asymptotic Assouad--Nagata dimension, and that
\begin{equation}\label{7.8}
  |K\cap B_H(R)|\leqslant D(1+R)^d\qquad(R\geqslant0)
\end{equation}
for some constants $D,d$. Let $E$ contain $H$ as a subgroup of finite index. Then $E$ satisfies the Baum--Connes conjecture. Moreover, for every word length on $E$, there are constants $C>0$ and $R_0>e$ such that
\begin{equation}\label{7.9}
  0\leqslant\log C_E(R) \leqslant CR\sqrt{\frac{\log\log R}{\log R}} \qquad(R\geqslant R_0).
\end{equation}
\end{lemma}

\begin{proof}
We let $a=[E:H]$. Using the coset construction~\eqref{6.36}--\eqref{6.38} from the proof of Theorem \ref{t6.1}, we obtain a homomorphism
\begin{equation}
  \Theta\colon E\longrightarrow W=L_0^a\rtimes S_a
\end{equation}
whose kernel $K'$ lies in $K$. The group $W$ acts properly and cocompactly on the $a$-fold product of the given space. This product is proper and $\operatorname{CAT}(0)$ and has finite asymptotic Assouad--Nagata dimension. By~\eqref{7.8} and the comparison of word lengths as in~\eqref{6.39}, $K'$ meets word balls of $E$ in at most polynomially many elements.

Give $Q'=\Theta(E)$ the quotient word length from $E$. By comparison with a word length on $W$, there exists  $b\geqslant1$ such that
\begin{equation}\label{7.11}
  C_{Q'}(R)\leqslant C_W(bR).
\end{equation}
For~\eqref{7.11}, we use the fact that the restriction of the regular representation of $W$ to $Q'$ is a direct sum of copies of the regular representation of $Q'$. We apply Theorem \ref{t1.4} to $W$ and then Proposition \ref{p6.3} to $E\to Q'$ to obtain~\eqref{7.9}. Finally, we apply Lemma \ref{l6.4} to $E\to Q'$ to prove the Baum--Connes conjecture for $E$.
\end{proof}

\subsection{Polynomial and exponential growth in the kernel}\label{s7.2}

We now count elements of the amenable kernel in word balls of the lattice. Under condition~\eqref{7.2}, by polynomial growth of $A$ there is a polynomial bound. If the commutation condition fails or $A$ has exponential growth, exponentially many elements of $N$ occur in these balls.

\begin{proposition}\label{p7.4}
Fix a word length $w$ on $\Gamma$. If $[\mathfrak s_{\mathrm{nc}},\mathfrak r]=0$ and $A$ has polynomial growth, then there are constants $D>0$ and $d\geqslant0$ such that
\begin{equation}\label{7.12}
  |V\cap B_w(R)|\leqslant D(1+R)^d\qquad(R\geqslant0).
\end{equation}
Otherwise, there are constants $c>0$ and $R_0>0$ such that
\begin{equation}\label{7.13}
  |N\cap B_w(R)|\geqslant e^{cR}\qquad(R\geqslant R_0).
\end{equation}
\end{proposition}

\begin{proof}
First suppose that $[\mathfrak s_{\mathrm{nc}},\mathfrak r]=0$ and that $A$ has polynomial growth. We then have a direct sum of ideals
\begin{equation}
  \mathfrak g=\mathfrak a\oplus\mathfrak s_{\mathrm{nc}}.
\end{equation}
Let $\widetilde A$ and $\widetilde S$ be the simply connected Lie groups with these Lie algebras. The universal covering homomorphism has the form
\begin{equation}
  p\colon\widetilde A\times\widetilde S\longrightarrow G^\circ
\end{equation}
and has discrete central kernel. Give the two factors left-invariant Riemannian metrics and give their product the Riemannian product metric. This metric descends to a left-invariant metric on $G^\circ$.

Since $\Gamma_0$ has finite index in $\Gamma$, by comparison of word lengths there is a constant $b>0$ such that each $\gamma\in\Gamma_0\cap B_w(R)$ has Riemannian distance at most $b(1+R)$ from the identity. Lift a shortest path from the identity to $\gamma$ to the covering group. Its endpoint $(a,s)$ satisfies
\begin{equation}\label{7.16}
  d_{\widetilde A}(e,a)\leqslant b(1+R),\qquad d_{\widetilde S}(e,s)\leqslant b(1+R).
\end{equation}
If $\gamma\in V$, then its action on $\mathfrak l$ is trivial, so $s\in Z(\widetilde S)$. The center $Z(\widetilde S)$ is finitely generated abelian and undistorted in $\widetilde S$ \cite[Lemma~6.3]{MR2309152}. By~\eqref{7.16}, there are at most polynomially many possibilities for $s$.

We let $\widetilde\Gamma=p^{-1}(\Gamma_0)$ and
\begin{equation}
  \widetilde N =\{a\in\widetilde A \mid (a,e)\in\widetilde\Gamma\}.
\end{equation}
This is a discrete subgroup of $\widetilde A$. For a fixed $s$, the set of $a$ with $(a,s)\in\widetilde\Gamma$ is either empty or a coset $a_0\widetilde N$. If both $a_0$ and $a_0n$ have distance at most $b(1+R)$ from the identity, then
\begin{equation}\label{7.18}
  d_{\widetilde A}(e,n)\leqslant2b(1+R).
\end{equation}
The group $\widetilde A$ has polynomial growth, because it has the same Lie algebra as $A$. Since $\widetilde N$ is discrete, at most polynomially many $n$ satisfy~\eqref{7.18}: disjoint translates of a fixed small identity neighborhood fit inside a ball of comparable radius. We obtain a polynomial bound for $|V\cap\Gamma_0\cap B_w(R)|$. Since $V\cap\Gamma_0$ has finite index in $V$, the same conclusion holds for $|V\cap B_w(R)|$.

Now suppose that $A$ does not have polynomial growth. By~\cite[Theorem~II.3]{MR369608}, $A$ has exponential growth. Its cocompact lattice $N$ also has exponential growth. A finite generating set of $N$ has bounded word length in $\Gamma$, so intrinsic word balls of radius $R$ in $N$ lie in word balls of radius $bR$ in $\Gamma$ for some $b>0$. We thus obtain the exponential lower bound~\eqref{7.13}.

It remains to consider the case $[\mathfrak s_{\mathrm{nc}},\mathfrak r]\ne0$. We choose a noncompact simple ideal $\mathfrak s_1$ of $\mathfrak s_{\mathrm{nc}}$ that acts nontrivially on $\mathfrak r$. Its representation on $\mathfrak r$ is faithful because $\mathfrak s_1$ is simple. Choose a nonzero element $x$ in a maximal real split abelian subalgebra of $\mathfrak s_1$. Such an element acts diagonalizably over $\R$ in every finite dimensional representation. Its action on $\mathfrak r$ is nonzero; after replacing $x$ by $-x$ if necessary, we can choose $\lambda>0$ and $y\in\mathfrak r\setminus\{0\}$ such that
\begin{equation}\label{7.19}
  [x,y]=\lambda y.
\end{equation}

Let $\mathfrak u$ be the nilradical of $\mathfrak g$, that is, its largest nilpotent ideal. By~\cite[Theorem~2.3]{MR3358545}, $[\mathfrak g,\mathfrak r]\subseteq\mathfrak u$. Since $\lambda>0$, we obtain $y\in\mathfrak u$ from~\eqref{7.19}. Let $U$ be the connected nilpotent normal subgroup with Lie algebra $\mathfrak u$. Its maximal compact subgroup is a central torus $T$, which is characteristic in $U$. The connected group $G^\circ$ acts trivially on $T$, since the automorphism group of a torus is discrete. Thus the Lie algebra of $T$ is central in $\mathfrak g$. If $\exp(\R y)$ had compact closure, it would lie in $T$, contradicting $[x,y]=\lambda y\ne0$. A one-parameter subgroup of a Lie group either has compact closure or is a closed copy of $\R$. Consequently,
\begin{equation}\label{7.20}
  t\longmapsto\exp(ty)
\end{equation}
is a proper map from $\R$ to $A$.

For any left-invariant Riemannian distance $d$ on $G^\circ$, by the identity
\begin{equation}
  \exp(sx)\exp(y)\exp(-sx)=\exp(e^{\lambda s}y)
\end{equation}
there is a constant $b>0$ such that
\begin{equation}
  d(e,\exp(uy))\leqslant b(1+\log u)\qquad(u\geqslant1).
\end{equation}
We choose a compact set $K\subseteq A$ with $A=NK$. For each positive integer $j$, we write
\begin{equation}
  \exp(jy)=n_jk_j,\qquad n_j\in N,\quad k_j\in K.
\end{equation}
By compactness of $K$, we know $d(e,n_j)\leqslant b'(1+\log j)$ for a constant $b'>0$. If $n_j=n_{j'}$, then
\begin{equation}\label{7.24}
  \exp((j'-j)y)=k_j^{-1}k_{j'}\in K^{-1}K.
\end{equation}
Since the map in~\eqref{7.20} is proper, we obtain a uniform bound on $|j-j'|$ from~\eqref{7.24}. Hence the elements $n_1,\ldots,n_m$ include at least a fixed positive multiple of $m$ distinct elements. The cocompact action of $\Gamma_0$ on $G^\circ$, together with the finite index comparison with $\Gamma$, bounds $w(n_j)$ by a constant times $1+\log j$. Taking $m$ exponential in $R$, we obtain $|N\cap B_w(R)|\geqslant e^{cR}$ for all sufficiently large $R$.
\end{proof}

\begin{proof}[Proof of Theorem \ref{t7.1}]
If condition~\ref{t7.1(3)} holds, then by Lemma \ref{l7.2} and Proposition \ref{p7.4}, the homomorphism $\rho|_\Gamma\colon\Gamma\to Q$ defined by~\eqref{7.6} and~\eqref{7.7} has amenable kernel $V$ satisfying~\eqref{7.12}. The group $Q$ acts properly and cocompactly on a proper $\operatorname{CAT}(0)$ space of finite asymptotic Assouad--Nagata dimension. We apply Lemma \ref{l7.3} to obtain~\eqref{7.5} and the Baum--Connes conjecture for every finite index supergroup $\Lambda$ of $\Gamma$. In particular, the upper and lower decay rates of $\Gamma$ vanish.

If condition~\ref{t7.1(3)} fails, then by Proposition \ref{p7.4} we have $|N\cap B_w(R)|\geqslant e^{cR}$ for all large $R$. Since $N$ is amenable and normal in $\Gamma$, we obtain from Proposition \ref{p6.3} that
\begin{equation}\label{7.25}
  C_w(R)\geqslant |N\cap B_w(R)|^{1/2}\geqslant e^{cR/2}.
\end{equation}
By~\eqref{7.25}, the lower decay rate is positive. This proves the equivalence and the final assertion of Theorem \ref{t7.1}.
\end{proof}

\subsection{Semisimple factors commuting with the solvable radical}\label{s7.3}

We now prove the Baum--Connes conjecture when the noncompact semisimple part commutes with the solvable radical, without assuming polynomial growth of the radical. The lattices in this larger class may have positive lower decay rate. We construct a normal subgroup with amenable quotient and apply Lemma \ref{l7.3} to this subgroup.

\begin{theorem}\label{t7.5}
Let $G$ be a Lie group with finitely many connected components, and let $\Gamma<G$ be a cocompact lattice. We write
\begin{equation}
  \mathfrak g =\mathfrak r\rtimes (\mathfrak s_{\mathrm c}\oplus\mathfrak s_{\mathrm{nc}}),
\end{equation}
where $\mathfrak r$ is the solvable radical and $\mathfrak s_{\mathrm c}$ and $\mathfrak s_{\mathrm{nc}}$ are the sums of the compact and noncompact simple ideals of a Levi subalgebra. If
\begin{equation}\label{7.27}
  [\mathfrak s_{\mathrm{nc}},\mathfrak r]=0,
\end{equation}
then $\Gamma$ satisfies the Baum--Connes conjecture.
\end{theorem}

We use the following consequence of the partial assembly theorem of Chabert and Echterhoff.

\begin{lemma}\label{l7.6}
Let $E$ be a countable discrete group and let $C$ be a normal subgroup such that $E/C$ is amenable. Suppose that every subgroup $F$ with $C\leqslant F\leqslant E$ and $[F:C]<\infty$ satisfies the Baum--Connes conjecture. Then $E$ satisfies the Baum--Connes conjecture.
\end{lemma}

\begin{proof}
By~\cite[Theorem~3.3 and Corollary~3.4]{MR1836047}, it suffices to prove that $E/C$ satisfies the Baum--Connes conjecture with arbitrary coefficients and that the preimage in $E$ of every finite subgroup of $E/C$ satisfies the Baum--Connes conjecture. Since $E/C$ is amenable, it satisfies the conjecture with arbitrary coefficients by~\cite[Corollary~9.2]{MR1821144}. Each such preimage is a subgroup $F$ containing $C$ with $[F:C]<\infty$, so it satisfies the conjecture by hypothesis.
\end{proof}

\begin{proof}[Proof of Theorem \ref{t7.5}]
We use the notation of Lemma \ref{l7.2}. In particular, $A$ is the connected amenable radical, $N=\Gamma\cap A$, and $\Gamma_0=\Gamma\cap G^\circ$. If $\mathfrak s_{\mathrm{nc}}=0$, then $G^\circ=A$, so $\Gamma$ is amenable. In this case the Baum--Connes conjecture holds by~\cite[Corollary~9.2]{MR1821144}. We now assume that $\mathfrak s_{\mathrm{nc}}\ne0$.

Let $S$ be the connected Lie subgroup of $G^\circ$ with Lie algebra $\mathfrak s_{\mathrm{nc}}$, and let $p\colon\widetilde S\to S$ be its universal covering homomorphism. By~\eqref{7.27}, we have
\begin{equation}\label{7.28}
  G^\circ=AS, \qquad [A,S]=\{e\}.
\end{equation}
The subgroup $S$ need not be closed; we use the decomposition~\eqref{7.28} and the homomorphism from $\widetilde S$.

\medskip
\noindent\emph{A finite index subgroup acts on $N$ by inner automorphisms.} Let
\begin{equation}
  \mathcal N=\{a\in A \mid aNa^{-1}=N\}
\end{equation}
be the normalizer of $N$ in $A$. This is a closed subgroup containing $N$. Since $N$ is a cocompact lattice in $A$, the quotient $\mathcal N/N$ is compact. The connected group $\mathcal N^\circ$ centralizes the discrete group $N$. Thus every element of $\mathcal N^\circ N$ acts on $N$ by an inner automorphism, that is, by conjugation by an element of $N$. The subgroup $\mathcal N^\circ N$ is open in $\mathcal N$ and has finite index, since $\mathcal N/N$ is compact.

Every $\gamma\in\Gamma_0$ has the form $as$ with $a\in A$ and $s\in S$. The element $s$ centralizes $N$, and $a$ normalizes $N$ because $\gamma$ does. It follows that
\begin{equation}\label{7.30}
  \Gamma_1 =\{\gamma\in\Gamma_0 \mid \text{conjugation by $\gamma$ on $N$ is inner}\}
\end{equation}
has finite index in $\Gamma_0$. Both $\Gamma_0$ and $N$ are normal in $\Gamma$, so $\Gamma_1$ is normal in $\Gamma$.

\medskip
\noindent\emph{The centralizer has amenable quotient.} We let
\begin{equation}
  C=\{\gamma\in\Gamma_1 \mid \gamma n=n\gamma \text{ for every }n\in N\}.
\end{equation}
Then $C$ is normal in $\Gamma$. By the definition of $\Gamma_1$ in~\eqref{7.30}, we have
\begin{equation}\label{7.32}
  \Gamma_1=NC, \qquad N\cap C=Z(N), \qquad \Gamma_1/C\cong N/Z(N).
\end{equation}
By~\eqref{7.32}, $\Gamma/C$ is amenable: it contains the amenable group $N/Z(N)$ as a subgroup of finite index.

We will apply Lemma \ref{l7.3} to $C$. First, $C$ is finitely generated. Indeed, $\pi\colon G^\circ\to L=G^\circ/A$ induces an exact sequence
\begin{equation}
  1\longrightarrow Z(N)\longrightarrow C \longrightarrow\pi(\Gamma_1)\longrightarrow1.
\end{equation}
The group $N$ is virtually polycyclic by Lemma \ref{l7.2}, so $Z(N)$ is finitely generated. The group $\pi(\Gamma_1)$ is a cocompact lattice in the connected Lie group $L$, so it is also finitely generated.

\medskip
\noindent\emph{The kernel meets word balls of $C$ in polynomially many elements.} Let
\begin{equation}
  M=\{a\in A \mid an=na\text{ for every }n\in N\}.
\end{equation}
Then $M$ is closed, $M\cap N=Z(N)$, and $M/Z(N)$ is compact. To prove that $M/Z(N)$ is compact, note that $MN$ contains the open subgroup $\mathcal N^\circ N$ of $\mathcal N$. Thus $MN$ is closed in $\mathcal N$, and
\begin{equation}
  M/Z(N)\cong MN/N
\end{equation}
is a closed subgroup of the compact group $\mathcal N/N$. Since $Z(N)$ is a finitely generated abelian cocompact lattice in $M$, the group $M$ is compactly generated. By comparison of word lengths, there exist constants $D_0,d_0$ with
\begin{equation}\label{7.36}
  \bigl|Z(N)\cap B_M(R)\bigr| \leqslant D_0(1+R)^{d_0}.
\end{equation}
Here $B_M(R)$ denotes a word ball for a compact symmetric generating set of $M$.

We restrict the homomorphism $\rho\colon G\to\operatorname{Aut}(\mathfrak l)$ to $C$, and let
\begin{equation}
  L_0=\rho(C),\qquad K=\ker(\rho|_C)=C\cap V.
\end{equation}
The subgroup $K$ is amenable. Since $\Gamma_1=NC$ and $\rho(N)=\{e\}$, we have $L_0=\rho(\Gamma_1)$. This subgroup has finite index in $Q=\rho(\Gamma)$, so it acts properly and cocompactly on the symmetric space $X$ of Lemma \ref{l7.2}.

Every element $c\in C$ can be written $c=m p(s)$ with $m\in M$ and $s\in\widetilde S$. Indeed, write $c=a p(s)$ using~\eqref{7.28}; then $a$ centralizes $N$ because both $c$ and $p(s)$ do. We choose such a decomposition for each element of a finite symmetric generating set of $C$. We choose word lengths on $M$ and $\widetilde S$ defined by compact symmetric generating sets. Since $M$ and $p(\widetilde S)$ commute, we can multiply the chosen decompositions and write each $c\in B_C(R)$ in the form
\begin{equation}\label{7.38}
  c=m p(s),\qquad |m|_M\leqslant bR, \qquad |s|_{\widetilde S}\leqslant bR
\end{equation}
for a constant $b$ independent of $c$ and $R$.

If $c\in K$, then $s\in Z(\widetilde S)$, because the action of $\widetilde S$ on $\mathfrak l$ is its adjoint representation. Chatterji, Pittet, and Saloff-Coste proved that $Z(\widetilde S)$ is undistorted in $\widetilde S$ \cite[Lemma~6.3]{MR2309152}. Since this center is finitely generated abelian, at most polynomially many $s$ satisfy the bound in~\eqref{7.38}.

We fix one such $s$. If $m p(s)$ and $m_0p(s)$ both belong to $C$, then
\begin{equation}\label{7.39}
  m_0^{-1}m\in C\cap M=Z(N).
\end{equation}
If both $m$ and $m_0$ have length at most $bR$, their quotient has length at most $2bR$. By~\eqref{7.39} and~\eqref{7.36}, there are at most polynomially many choices of $m$ for this $s$. We conclude that
\begin{equation}\label{7.40}
  |K\cap B_C(R)|\leqslant D(1+R)^d \qquad(R\geqslant0)
\end{equation}
for some constants $D,d$.

\medskip
\noindent\emph{The Baum--Connes conjecture for $\Gamma$.} The surjection $C\to L_0$ now satisfies the hypotheses of Lemma \ref{l7.3}. Hence every group $F$ with $C\leqslant F\leqslant\Gamma$ and $[F:C]<\infty$ satisfies the Baum--Connes conjecture. Since $\Gamma/C$ is amenable, we conclude by Lemma \ref{l7.6} that $\Gamma$ satisfies the Baum--Connes conjecture.
\end{proof}

\begin{remark}\label{r7.7}
In~\eqref{7.40}, we use the word length of $C$. We do not need a polynomial bound inside word balls of $\Gamma$. Thus we can apply Theorem \ref{t7.5} even when the amenable radical has exponential growth and $\Gamma$ has positive lower decay rate.
\end{remark}

\begin{remark}\label{r7.8}
For a finitely generated amenable group $\Gamma$ and any word length $w$, we have
\begin{equation}\label{7.41}
  C_w(R)=|B_w(R)|^{1/2}.
\end{equation}
Indeed, the upper bound follows from~\eqref{1.8}, while for the lower bound we use amenability to obtain $\|\lambda(1_{B_w(R)})\|=|B_w(R)|$ by testing convolution on normalized characteristic functions of F{\o}lner sets. Thus the upper and lower decay rates of a finitely generated amenable group coincide and equal half its exponential growth rate.

For example, let
\begin{equation}
  A=\begin{pmatrix}2&1\\1&1\end{pmatrix}, \qquad \Gamma=\mathbb Z^2\rtimes_A\mathbb Z.
\end{equation}
The group $\Gamma$ is a cocompact lattice in the three-dimensional solvable Lie group $\mathbb R^2\rtimes_{A^t}\mathbb R$, where $A^t=\exp(t\log A)$. This Lie group, commonly denoted by $\mathrm{Sol}$, has exponential growth. Consequently, $\Gamma$ has strictly positive lower decay rate by Theorem \ref{t7.1}. In contrast, the integer Heisenberg lattice has polynomial growth and hence rapid decay by~\eqref{7.41}.

The Sol lattice $\Gamma$ embeds into $\mathrm{SL}_3(\mathbb Z)$ by the homomorphism
\begin{equation}
  (x,m)\longmapsto \begin{pmatrix}A^m&x\\0&1\end{pmatrix};
\end{equation}
see \cite[Remark~8.6]{MR1907596}. If a finitely generated group $\Lambda$ contains $\Gamma$ as a subgroup, then there is a constant $a>0$ such that
\begin{equation}
  C_{w_\Lambda}(aR)\geqslant C_{w_\Gamma}(R).
\end{equation}
Indeed, $w_\Lambda(g)\leqslant aw_\Gamma(g)$ for every $g\in\Gamma$, and the restriction of the regular representation of $\Lambda$ to $\Gamma$ is a direct sum of copies of the regular representation of $\Gamma$. It follows that $\mathrm{SL}_n(\mathbb Z)$ has strictly positive lower decay rate for every $n\geqslant3$. Thus we cannot omit the cocompactness assumption in Theorem \ref{t1.3}.
\end{remark}

\begingroup
\let\bold\mathbf
\providecommand{\scr}{\mathscr}

\endgroup

\end{document}